\documentclass[a4paper,11pt]{article}
\usepackage[utf8]{inputenc}
\usepackage{indentfirst} % Indent first paragraph after section headings
\usepackage{amsmath,amssymb,mathtools}
\usepackage{amsthm} % Provides theorem environments (theorem, lemma, etc.)
\usepackage{geometry} 
\usepackage{fancyhdr} % Custom headers and footers
\usepackage{authblk}  % Supports multiple authors with affiliations
\usepackage{graphicx} 
\usepackage{microtype} % Small adjustments to avoid overfull lines
\usepackage{tikz}
\usetikzlibrary{arrows.meta,calc}

\usepackage{xcolor,soul} % Highlighting and strikeout (\hl, \st)
\usepackage{booktabs} % Better rules for tables
\usepackage{subcaption,siunitx} 
\usepackage[title]{appendix}
\usepackage{hyperref}
\hypersetup{
    colorlinks=true, % Use colored links instead of boxes
    linkcolor=blue,  % Internal links color
    citecolor=blue,  % Citation links color
    urlcolor=blue    % URL links color
}

\usepackage[style=numeric-comp, sorting=none]{biblatex}
\theoremstyle{definition} % bold heading, upright body
\newtheorem{definition}{Definition}[section] % For definitions; owns the counter
\theoremstyle{plain} %bold heading, italic body

\newtheorem{lemma}[definition]{Lemma}
\newtheorem{theorem}[definition]{Theorem} % For observations following from the definitions
\theoremstyle{remark} % italic heading, upright body
\newcommand{\aver}[1]{\ensuremath{\{\!\{#1\}\!\}}} % Average operator (DG methods)
\newcommand{\jump}[1]{\ensuremath{[\![ #1 ]\!]}}   % Jump operator (DG methods)

\numberwithin{equation}{section}
\numberwithin{figure}{section}
\numberwithin{table}{section}
\title{\textbf{An Entropy Stable Split-Form DGSEM for the Rotating Reference Frame Compressible Navier--Stokes Equations}}

\author[1]{Abbas Ballout \thanks{Corresponding author: abbas.ballout@upm.es}}
\author[1]{Oscar A. Marino}
\author[1,2]{Gonzalo Rubio}
\author[1]{Linyang Zhu}
\author[1,2]{Esteban Ferrer}
\date{\today}

\affil[1]{ETSIAE-UPM-School of Aeronautics, Universidad Politécnica de Madrid, Plaza Cardenal Cisneros 3, E-28040 Madrid, Spain}
\affil[2]{Center for Computational Simulation, Universidad Politécnica de Madrid, Campus de Montegancedo, Boadilla del Monte, 28660 Madrid, Spain}

\begin{document}
\maketitle
\vspace{-25pt} 

\begin{abstract}
\noindent This work presents an entropy-stable split-form discontinuous Galerkin spectral element method (DGSEM) for the compressible Navier--Stokes equations in a single rotating reference frame, written in the absolute-velocity formulation. The paper makes three contributions. First, we derive the continuous entropy balance of the rotating-frame equations and show that the Coriolis source term makes no net contribution to it. Second, we derive an entropy-conserving two-point flux of Chandrashekar type for the rotating-frame equations. Third, when this flux is used as a two-point volume flux, it leaves a residual that arises from the jump in the rotational velocity between nodes of the same element. We show that this residual makes no net contribution to the entropy balance in straight-sided hexahedral elements for the degree of polynomiality $P\geq3$. Together, these results give a split-form DGSEM that satisfies a semi-discrete entropy inequality up to boundary terms. Viscous terms are unaffected by the change of frame and are discretized with the standard BR1 scheme. Numerical experiments demonstrate the spectral convergence of the scheme on an isentropic vortex carried by the rotation of the frame and its robustness on an under-resolved inviscid Taylor--Green vortex, for which the standard DGSEM diverges. Finally, the experiments demonstrate the validity of the formulation and of its implementation on a viscous flow past a rotating twisted blade at Reynolds $300$, computed with $5.4$ million degrees of freedom per variable on $1120$ cores.
\end{abstract}
\vspace{0pt} 


\section{Introduction}
\label{sec:introduction}

Rotating machinery is ubiquitous in engineering and physical sciences: axial and centrifugal compressors and turbines, wind and tidal turbines, pumps, marine and aircraft propellers, rotorcraft, and stirred-tank reactors all involve fluid motion relative to one or more rotating components~\cite{tucker2011computation,porte2020wind,costes2012rotorcraft,joshi2011cfd}. A widely adopted strategy for these flows is to recast the governing equations in a reference frame attached to the rotating component~\cite{sauvage2024numerical}. In this rotating-frame description, the rotor geometry becomes stationary, consequently removing the need for dynamically rotating sliding meshes~\cite{ferrer2012high,bergmann2024numerical} or arbitrary-Lagrangian--Eulerian computations~\cite{koprivaMovingMesh2016,schnuecke2020entropy}. As a result, these frame-based formulations are substantially more computationally efficient than their moving-mesh counterparts and have become a standard tool in industrial analysis. For configurations with a single rotating component, the single rotating reference frame (SRF) approach suffices~\cite{cariglino2014external,bassi2014high,bassi2016assessment,ricci2020hovering,Demir2024}, while when stationary and rotating components coexist, the multiple rotating reference frame model partitions the domain into subdomains, each advanced in its own frame and coupled across fixed interfaces~\cite{Pauli2015,stergiannis2016cfd,silva2021simple}.

High-order methods are increasingly employed in computational fluid dynamics (CFD) due to their low dispersion and dissipation errors~\cite{abgrall2017high}, which are essential for scale-resolving simulations in general and for accurately capturing the vortical wakes, tip vortices, and turbulent boundary layers characteristic of rotating machinery in particular. The rotating-frame Euler and Reynolds-averaged Navier--Stokes equations have been solved using high-order methods for hovering rotors~\cite{ricci2020hovering,silva2021simple}, axial compressors and low-pressure turbine cascades~\cite{bassi2016assessment,hillewaert2014assessment}, and wind turbines~\cite{stergiannis2016cfd}. Among high-order methods, the discontinuous Galerkin (DG) discretization combines geometric flexibility on unstructured curvilinear meshes with compact data locality and excellent parallel scalability~\cite{hesthavenWarburton2008,cockburnShu2001RKDG}, making DG particularly attractive for large-scale high-fidelity simulations.

Despite these advantages, high-order discretizations are fragile for under-resolved nonlinear problems. Aliasing errors arising from nonlinear flux evaluations can lead to an unphysical growth of kinetic energy and entropy, ultimately resulting in numerical instability. A systematic and mathematically rigorous framework was introduced to overcome this problem using the discontinuous Galerkin spectral element method (DGSEM)~\cite{gassner2013skew,carpenter2014}. Under an appropriate choice of quadrature, the DGSEM framework enables the construction of provably entropy-conservative discretizations for a broad class of nonlinear hyperbolic systems that enforce stability directly through the discrete formulation without the use of ad-hoc techniques or the addition of numerical diffusion, while preserving high-order accuracy~\cite{gassner2013skew,gassnerWintersKopriva2016,winters2018comparative,chan2018,ranocha2018comparison,renac2019entropy,waruszewski2022}. Such discretizations have been applied successfully to a variety of problems, including magnetohydrodynamics, incompressible flows, Reynolds-averaged Navier--Stokes and multiphase flows~\cite{gassnerWellbalancedSWE2016,Winters2016,lodares2022entropy,manzanero2020,manzanero2020entropy,ntoukas2022entropy}.

The mathematical foundation for these stability guarantees originates from the entropy framework introduced by \textcite{tadmor1987numerical} and outlined in his later work~\cite{tadmor2003entropy}. His notion of entropy-conservative fluxes underpins a family of two-point numerical fluxes for the compressible Euler equations, including those of \textcite{ismailRoe2009} and the kinetic-energy-preserving, entropy-conservative flux of \textcite{chandrashekar2013}. Building on Tadmor's entropy framework, \textcite{fisher2013high} first combined entropy-conservative fluxes with summation-by-parts (SBP) finite-difference operators through a flux-differencing formulation. Recognizing that the differentiation operators of DGSEM on Gauss--Lobatto nodes also satisfy an SBP property, \textcite{gassner2013skew} extended this formulation to DGSEM, while \textcite{carpenter2014} established the corresponding discrete entropy analysis. Subsequently, these ideas were generalized to curvilinear meshes by \textcite{gassnerWintersKopriva2016}. In these formulations, viscous terms are typically discretized using the Bassi--Rebay (BR1) scheme~\cite{bassiRebay1997}, which has also been shown to be entropy stable on Gauss--Lobatto nodes~\cite{gassnerBR12018}.

While entropy stability is well established for the compressible Navier--Stokes equations in an inertial frame and on moving meshes, its extension to the rotating-frame formulation used for rotating machinery has, to the best of our knowledge, not yet been addressed. Entropy-stable DG schemes with Coriolis forces have been developed for geophysical flows~\cite{waruszewski2022,souza2023flux,ricardo2024conservation,ricardo2024entropy}, but these use the relative-velocity formulation, whereas the absolute-velocity formulation is used here. The closest account is the work of \textcite{schnuecke2020entropy} on moving meshes, where the convective flux $\boldsymbol{F}-\nu\boldsymbol{q}$ has the same structure as the rotating-frame flux considered here, with a grid velocity $\nu$ in place of the frame velocity. They constructed entropy-conserving fluxes from a generalized entropy condition, in which the grid velocity leaves a residual between nodes. In their analysis, the entropy contribution of this residual is cancelled by the time derivative of the Jacobian. The rotating-frame flux here leaves the same kind of residual. Since the mesh is fixed, however, nothing cancels its contribution, which must therefore vanish on its own. Here we show that, for the rigid-rotation frame velocity, it vanishes exactly on straight-sided elements, so that the scheme remains entropy conserving.

In this work we consider a single rotating reference frame, written in the absolute-velocity formulation, and make three contributions. First, in this formulation, the Coriolis source is shown to be \emph{entropy neutral}, so that it makes no net contribution to the entropy balance. Second, we derive an entropy-conserving two-point flux of Chandrashekar type for the rotating frame. Third, the flux leaves a residual between nodes of the same element, caused by the jump in the frame velocity, and we show that this residual makes no net contribution to the entropy balance on straight-sided elements with polynomial degree $P\geq3$. Together, these results yield a rotating-frame DGSEM that satisfies a semi-discrete entropy inequality. Viscous terms are unaffected by the change of frame and are carried through the analysis for completeness. Section~\ref{sec:governing-equations} presents the governing equations, and Section~\ref{sec:continuous-entropy} derives the continuous entropy balance. Section~\ref{sec:Discretization} introduces the DGSEM discretization on curvilinear meshes, and Section~\ref{sec:discrete-entropy} constructs the entropy-conserving flux and the split-form volume discretization and proves the semi-discrete entropy statement. Section~\ref{sec:numerical-experiments} demonstrates the robustness, accuracy and validity of the scheme, and Section~\ref{sec:conclusion} concludes the paper.

\section{Governing Equations}
\label{sec:governing-equations}
In this section, we present the compressible Navier--Stokes equations in the absolute reference frame and state their rotating-frame counterpart.

Let $\mathcal{D} \subset \mathbb{R}^3$ be an open bounded spatial domain with boundary $\partial\mathcal{D}$ and $(0,t_f]$ a time interval, with $\boldsymbol{x}\in\mathcal{D}$ denoting the spatial coordinate. We denote by $\rho$ the fluid density, $\boldsymbol{u}$ the absolute velocity, $p$ the pressure, $E$ the specific total energy, $\boldsymbol{\tau}$ the viscous stress tensor, and $\boldsymbol{j}_h$ the heat flux vector. The source-free compressible Navier--Stokes equations in an inertial frame are given by
\begin{subequations}
\label{eq:NS_absolute}
\begin{align}
  \partial_t \rho + \nabla \cdot (\rho \boldsymbol{u}) &= 0, \label{eq:NS_abs_cont} \\ 
  \partial_t (\rho \boldsymbol{u}) + \nabla \cdot \left(\rho \boldsymbol{u}\boldsymbol{u} + p\boldsymbol{I}_3\right) &= \nabla \cdot \boldsymbol{\tau}, \label{eq:NS_abs_mom} \\
  \partial_t (\rho E) + \nabla \cdot \left((\rho E + p)\boldsymbol{u}\right) &= \nabla \cdot (\boldsymbol{\tau}\boldsymbol{u}) - \nabla \cdot \boldsymbol{j}_h, \label{eq:NS_abs_en}
\end{align}
\end{subequations}
for $(\boldsymbol{x}, t) \in \mathcal{D} \times (0,t_f]$. The equations are then augmented by closure relations. We consider an ideal gas, for which the equation of state is given by
\begin{equation}
\rho E = \rho e + \frac{1}{2}\rho |\boldsymbol{u}|^2
= \frac{p}{\gamma - 1} + \frac{1}{2}\rho |\boldsymbol{u}|^2,
\label{eq:total-energy}
\end{equation}
where $e$ and $E=e+\tfrac12|\boldsymbol{u}|^2$ are the specific internal and specific total energies, so that $\rho e$ and $\rho E$ are the internal and total energies per unit volume, and $\gamma$ is the ratio of specific heats. The viscous stress tensor $\boldsymbol{\tau}$ for a Newtonian fluid is modelled as
\begin{equation}
\boldsymbol{\tau} = \mu \left( \nabla \boldsymbol{u} + (\nabla \boldsymbol{u})^{\top}
- \frac{2}{3}(\nabla \cdot \boldsymbol{u}) \boldsymbol{I}_3 \right),
\label{eq:viscous-stress-stokes}
\end{equation}
where $\mu$ is the dynamic viscosity, and $\boldsymbol{I}_3$ is the $3\times3$ identity tensor. Finally, the heat flux vector $\boldsymbol{j}_h$ follows Fourier's law:
\begin{equation}
    \boldsymbol{j}_h = -\kappa \nabla T,
\label{eq:heat-flux}
\end{equation}
where $\kappa$ is the thermal conductivity and $T$ is the temperature, which for an ideal gas is given by the equation of state $p = \rho R T$, i.e.\ $T = p/(\rho R)$, with $R$ the specific gas constant. Throughout, the state is assumed to lie in the set of admissible states
\begin{equation}
\mathcal{A} \coloneqq \left\{ \boldsymbol{q} \in \mathbb{R}^5 : \rho > 0, \; p(\boldsymbol{q}) > 0 \right\},
\label{eq:admissible-set}
\end{equation}
where $\boldsymbol{q}=(\rho,\rho\boldsymbol{u},\rho E)^{\top}$ is the vector of conservative variables, on which the closure relations and the entropy function of Section~\ref{sec:continuous-entropy} are well defined. To complete the initial-boundary value problem, appropriate initial conditions are prescribed at $t = 0$ for all solution variables, and suitable boundary conditions are imposed on $\partial\mathcal{D}$ for all $t \in (0,t_f]$.

Now consider a reference frame rotating with constant angular velocity $\boldsymbol{\omega}$, of magnitude $\Omega=|\boldsymbol{\omega}|$, about a fixed axis passing through a reference point $\boldsymbol{x}_0$. The frame velocity $\boldsymbol{u}_\Omega$ at position $\boldsymbol{x}$ is
\begin{equation}
    \boldsymbol{u}_\Omega = \boldsymbol{\omega}\times(\boldsymbol{x}-\boldsymbol{x}_0),
\end{equation}
and the absolute velocity decomposes as
\begin{equation}
    \boldsymbol{u} = \boldsymbol{u}_r + \boldsymbol{u}_\Omega = \boldsymbol{u}_r + \boldsymbol{\omega}\times(\boldsymbol{x}-\boldsymbol{x}_0),
\end{equation}
where $\boldsymbol{u}_r \coloneqq \boldsymbol{u} - \boldsymbol{\omega}\times(\boldsymbol{x}-\boldsymbol{x}_0)$ is the velocity measured relative to the rotating frame, and $\times$ is the standard cross product of two vectors in $\mathbb{R}^3$. It is clear that the frame velocity is divergence-free:
\begin{equation}
    \nabla \cdot \boldsymbol{u}_\Omega = \nabla \cdot \left( \boldsymbol{\omega}\times(\boldsymbol{x}-\boldsymbol{x}_0) \right) = 0.
    \label{eq:frame-divergence-free}
\end{equation}

A central modelling choice for rotating reference frames is whether to solve for the velocity in the rotating frame (the relative, or reference, formulation) or for the absolute velocity (the absolute, or inertial, formulation). The relative formulation requires only minor modifications to an existing solver, mainly through the addition of Coriolis and centrifugal source terms. The absolute formulation however is more involved, as the equations would then include both absolute and relative velocities, but it confines the additional source to a single Coriolis term. Moreover, the main advantage of the absolute formulation is that it simplifies interface coupling when multiple frames are present~\cite{cariglino2014external}. For works that use the relative formulation, the reader can consult~\cite{bassi2014high,Pauli2015,Demir2024,sauvage2024numerical}. For the reasons given above, we adopt the absolute formulation~\cite{cariglino2014external,bassi2014high,silva2021simple,sauvage2024numerical} and write

\begin{subequations}
\label{eq:NS_rotating}
\begin{align}
\partial_t \rho + \nabla \cdot (\rho \boldsymbol{u}_r) &= 0, \label{eq:NS_rot_cont}\\[6pt]
\partial_t (\rho \boldsymbol{u})
+ \nabla \cdot \left(\rho \boldsymbol{u}_r \boldsymbol{u} + p\boldsymbol{I}_3\right)
&= \nabla \cdot \boldsymbol{\tau} -\rho\,(\boldsymbol{\omega}\times \boldsymbol{u})
, \label{eq:NS_rot_mom}\\[6pt]
\partial_t (\rho E) + \nabla \cdot \left(\rho E\boldsymbol{u}_r + p\boldsymbol{u}\right)
&= \nabla \cdot (\boldsymbol{\tau} \boldsymbol{u} ) - \nabla \cdot \boldsymbol{j}_h . \label{eq:NS_rot_en}
\end{align}
\end{subequations}
Comparing~\eqref{eq:NS_rotating} with~\eqref{eq:NS_absolute}, the rotating-frame formulation introduces two modifications: the convective fluxes transport the conserved quantities with the relative velocity $\boldsymbol{u}_r$ rather than the absolute velocity $\boldsymbol{u}$, while the pressure work in the energy flux remains $p\boldsymbol{u}$, and the Coriolis source term $-\rho(\boldsymbol{\omega}\times\boldsymbol{u})$ appears on the right-hand side of~\eqref{eq:NS_rot_mom}. Notably, the Coriolis source only appears in the momentum equation and is independent of the choice of reference point $\boldsymbol{x}_0$ on the rotation axis. Additionally, the viscous contributions remain in the absolute reference frame.

We now write the Navier--Stokes equations in the inertial frame in a more compact form:
\begin{equation}
     \partial_t \boldsymbol{q}
     +\nabla\cdot\boldsymbol{F}^{\mathrm{NS}}(\boldsymbol{q})
     =\nabla \cdot \boldsymbol{F}^{\mathrm{v}}({\boldsymbol{q},\nabla \boldsymbol{q}})
     \label{eq:compact-NS}
\end{equation}
and for the rotating reference frame in the absolute formulation:
\begin{equation}
     \partial_t \boldsymbol{q}
     +\nabla\cdot\boldsymbol{F}^{\mathrm{SRF}}(\boldsymbol{q}, \boldsymbol{x})
     =\nabla \cdot \boldsymbol{F}^{\mathrm{v}}({\boldsymbol{q},\nabla \boldsymbol{q}})
     + \boldsymbol{s}^{\mathrm{SRF}} (\boldsymbol{q})
     \label{eq:compact-NS-SRF}
\end{equation}
with
\begin{equation}
\begin{aligned}
\boldsymbol{q} &= \begin{pmatrix} \rho \\[1mm] \rho \boldsymbol{u} \\[1mm] \rho E \end{pmatrix},
& \boldsymbol{F}^{\mathrm{NS}}(\boldsymbol{q}) &= \begin{pmatrix} \rho \boldsymbol{u}^{\top} \\[1mm] \rho \boldsymbol{u} \boldsymbol{u}^{\top} + p \boldsymbol{I}_3 \\[1mm] (\rho E+p)\boldsymbol{u}^{\top} \end{pmatrix},
& \boldsymbol{F}^{\mathrm{SRF}}(\boldsymbol{q}, \boldsymbol{x}) &= \begin{pmatrix} \rho \boldsymbol{u}_r^{\top} \\[1mm] \rho \boldsymbol{u} \boldsymbol{u}_r^{\top} + p \boldsymbol{I}_3 \\[1mm] \rho E\boldsymbol{u}_r^{\top}+p\boldsymbol{u}^{\top} \end{pmatrix}, \\[2mm]
\boldsymbol{F}^{\mathrm{v}}(\boldsymbol{q}, \nabla \boldsymbol{q}) &= \begin{pmatrix} \boldsymbol{0} \\[1mm] \boldsymbol{\tau} \\[1mm] (\boldsymbol{\tau} \boldsymbol{u} - \boldsymbol{j}_h)^{\top} \end{pmatrix},
& \boldsymbol{s}^{\mathrm{SRF}}(\boldsymbol{q}) &= \begin{pmatrix} 0 \\[1mm] -\rho (\boldsymbol{\omega} \times \boldsymbol{u}) \\[1mm] 0 \end{pmatrix}.
\end{aligned}
\end{equation}
Note that the rotating-frame convective flux depends on position explicitly through $\boldsymbol{u}_\Omega(\boldsymbol{x})$, whereas the Coriolis source depends on the state alone.

\section{Continuous Entropy Statement}
\label{sec:continuous-entropy}
In this section, we establish the entropy stability properties of the rotating-frame Navier--Stokes equations~\eqref{eq:compact-NS-SRF} at the continuous level. We first recall the entropy framework for the standard Navier--Stokes equations in the inertial frame, then extend these results to the rotating reference frame and prove that the Coriolis source term is entropy-neutral.

\subsection{The entropy pair, entropy balance, and the entropy potential}
\label{subsec:entropy-pairs}
Both systems in Section~\ref{sec:governing-equations} are instances of a viscous system of conservation laws with a source term:
\begin{equation}
\partial_t \boldsymbol{q} + \nabla \cdot \boldsymbol{F}(\boldsymbol{q}) = \nabla \cdot \boldsymbol{F}^{\mathrm{v}}(\boldsymbol{q}, \nabla \boldsymbol{q}) + \boldsymbol{s}(\boldsymbol{q}),
\label{eq:conservation-law}
\end{equation}
where $\boldsymbol{F}$ is the convective (inviscid) flux, $\boldsymbol{F}^{\mathrm{v}}$ the viscous flux, and $\boldsymbol{s}$ a source. The inertial-frame system~\eqref{eq:compact-NS} is recovered by setting $\boldsymbol{s}=\boldsymbol{0}$ and $\boldsymbol{F}=\boldsymbol{F}^{\mathrm{NS}}$, and the rotating-frame system~\eqref{eq:compact-NS-SRF} by setting $\boldsymbol{s}=\boldsymbol{s}^{\mathrm{SRF}}$ and $\boldsymbol{F}=\boldsymbol{F}^{\mathrm{SRF}}$. We develop the entropy framework for the general form~\eqref{eq:conservation-law} and specialize it to each case.

Following the framework of \textcite{tadmor2003entropy}, an entropy analysis requires an entropy pair $(\eta, \boldsymbol{f}^{\eta})$ consisting of a convex entropy function $\eta(\boldsymbol{q})$, i.e.\ $\partial^2 \eta/\partial \boldsymbol{q}^2 > 0$ on the admissible set~\eqref{eq:admissible-set}, and its associated entropy flux $\boldsymbol{f}^{\eta}(\boldsymbol{q})$. The entropy variables are defined as the gradient of the entropy with respect to the conservative variables,
\begin{equation}
\boldsymbol{w} = \frac{\partial \eta}{\partial \boldsymbol{q}},
\label{eq:entropy-variables}
\end{equation}
with the pair satisfying the compatibility condition:
\begin{equation}
\frac{\partial \boldsymbol{f}^{\eta}}{\partial \boldsymbol{q}}=\boldsymbol{w}^{\top} \cdot \frac{\partial \boldsymbol{F}}{\partial \boldsymbol{q}}.
\label{eq:compatibility}
\end{equation}
Once an entropy pair is established, the entropy balance follows by multiplying the conservation law~\eqref{eq:conservation-law} by $\boldsymbol{w}^{\top}$. Using the chain rule and the compatibility condition~\eqref{eq:compatibility}, the temporal and convective terms become
\begin{equation}
\boldsymbol{w}^{\top} \partial_t \boldsymbol{q} = \partial_t \eta, \qquad \boldsymbol{w}^{\top} \nabla \cdot \boldsymbol{F} = \nabla \cdot \boldsymbol{f}^{\eta},
\label{eq:contraction-time-convective}
\end{equation}
while the viscous term splits, by the product rule, into a viscous entropy flux and a dissipation term,
\begin{equation}
\boldsymbol{w}^{\top} \left( \nabla \cdot \boldsymbol{F}^{\mathrm{v}} \right) = \nabla \cdot \left( \boldsymbol{w}^{\top} \boldsymbol{F}^{\mathrm{v}} \right) - \mathcal{D}^{\mathrm{v}},
\qquad
\mathcal{D}^{\mathrm{v}} \coloneqq \sum_{i=1}^{3} \left( \partial_{x_i} \boldsymbol{w} \right)^{\top} \boldsymbol{F}^{\mathrm{v}}_i \geq 0 ,
\label{eq:viscous-splitting}
\end{equation}
the nonnegativity holding for physical viscosity and heat conduction because the viscous flux, written in the entropy variables, is a symmetric positive-semidefinite gradient operator. This is a standard result which we take from the literature~\cite{gassnerBR12018}. Collecting these contributions yields the entropy balance
\begin{equation}
\partial_t \eta + \nabla \cdot \left( \boldsymbol{f}^{\eta} - \boldsymbol{w}^{\top} \boldsymbol{F}^{\mathrm{v}} \right) = -\mathcal{D}^{\mathrm{v}} + \boldsymbol{w}^{\top} \boldsymbol{s} .
\label{eq:entropy-balance-general}
\end{equation}
Thus, the entropy pair allows us to transform a conservation law of the general form~\eqref{eq:conservation-law} into an entropy balance equation~\eqref{eq:entropy-balance-general}, in which source terms contribute through their contraction with the entropy variables and through that contraction alone.

A further quantity, not required by the continuous analysis but central to the construction of entropy-conserving numerical fluxes in the sections that follow, is the entropy potential $\boldsymbol{\psi}$, defined by
\begin{equation}
\boldsymbol{\psi} = \boldsymbol{w}^{\top} \cdot \boldsymbol{F} - \boldsymbol{f}^{\eta}.
\label{eq:potential-definition}
\end{equation}

The entropy results for the source-free compressible Navier--Stokes equations in the inertial frame are well documented within the literature and are reviewed as follows. Here the source vanishes, $\boldsymbol{s}=\boldsymbol{0}$, and the balance~\eqref{eq:entropy-balance-general} reduces to $\partial_t \eta + \nabla \cdot (\boldsymbol{f}^{\eta} - \boldsymbol{w}^{\top}\boldsymbol{F}^{\mathrm{v}}) = -\mathcal{D}^{\mathrm{v}} \leq 0$. The mathematical entropy is taken as the negative physical entropy:
\begin{equation}
\eta(\boldsymbol{q})=-\frac{\rho s}{\gamma-1},
\quad \text{where} \quad
s=\ln p-\gamma\ln\rho,
\label{eq:entropy-function-intro}
\end{equation}
with $s$ being the non-dimensional specific entropy. This function is strictly convex in the conservative variables on the admissible set~\eqref{eq:admissible-set}. The corresponding entropy variables are
\begin{equation}
\boldsymbol{w} =
\begin{pmatrix}
\dfrac{\gamma - s}{\gamma - 1} - \dfrac{\rho |\boldsymbol{u}|^2}{2p} \\[8pt]
\dfrac{\rho \boldsymbol{u}}{p} \\[8pt]
-\dfrac{\rho}{p}
\end{pmatrix},
\label{eq:entropy-vars-intro}
\end{equation}
and the entropy flux and entropy potential for the standard Navier--Stokes equations are
\begin{equation}
    \boldsymbol{f}^{\eta,\mathrm{NS}} = - \frac{\rho s \boldsymbol{u}}{\gamma-1}, \qquad
    \boldsymbol{\psi}^{\mathrm{NS}} = \rho \boldsymbol{u}.
    \label{eq:entropy-pair-NS}
\end{equation}
These satisfy the compatibility condition~\eqref{eq:compatibility} and the potential definition~\eqref{eq:potential-definition}. We refer to~\cite{tadmor2003entropy} for the detailed derivations.

\subsection{Entropy analysis for the rotating frame}
\label{subsec:entropy-rotating}
For the rotating-frame Navier--Stokes equations~\eqref{eq:compact-NS-SRF}, we use the same entropy function~\eqref{eq:entropy-function-intro} and hence the same entropy variables~\eqref{eq:entropy-vars-intro}. The SRF-specific entropy flux and entropy potential hence are
\begin{equation}
\boldsymbol{f}^{\eta,\mathrm{SRF}} = - \frac{\rho s \boldsymbol{u}_r}{\gamma -1}, \qquad
\boldsymbol{\psi}^{\mathrm{SRF}} = \rho \boldsymbol{u}_r.
\label{eq:entropy-pair-SRF}
\end{equation}
It can be checked that they satisfy the compatibility condition~\eqref{eq:compatibility}.
% (Gonzalo): explicit-x compatibility argument, kept for possible future use
% They satisfy the compatibility condition~\eqref{eq:compatibility} for fixed $\boldsymbol{x}$. Because $\boldsymbol{F}^{\mathrm{SRF}}$ and $\boldsymbol{f}^{\eta,\mathrm{SRF}}$ also depend on $\boldsymbol{x}$ explicitly, the compatibility condition alone does not give the convective contraction in~\eqref{eq:contraction-time-convective}, since the chain rule produces additional terms from the explicit dependence. With~\eqref{eq:FSRF-structure} and $\boldsymbol{f}^{\eta,\mathrm{SRF}}=\boldsymbol{f}^{\eta,\mathrm{NS}}-\eta\,\boldsymbol{u}_\Omega$, these terms combine into
% \begin{equation}
% \boldsymbol{w}^{\top}\left(\nabla\cdot\boldsymbol{F}^{\mathrm{SRF}}\right)
% = \nabla\cdot\boldsymbol{f}^{\eta,\mathrm{SRF}} - \left(\boldsymbol{w}^{\top}\boldsymbol{q}-\eta\right)\nabla\cdot\boldsymbol{u}_\Omega
% = \nabla\cdot\boldsymbol{f}^{\eta,\mathrm{SRF}} - \rho\,\nabla\cdot\boldsymbol{u}_\Omega
% = \nabla\cdot\boldsymbol{f}^{\eta,\mathrm{SRF}},
% \label{eq:explicit-x-contraction}
% \end{equation}
% where $\boldsymbol{w}^{\top}\boldsymbol{q}-\eta=\rho$ for the entropy pair~\eqref{eq:entropy-function-intro}--\eqref{eq:entropy-vars-intro}, and the last equality uses that the frame velocity is divergence-free~\eqref{eq:frame-divergence-free}. The term $\rho\,\nabla\cdot\boldsymbol{u}_\Omega$ is the continuous counterpart of the frame-velocity residual $\aver{\rho}\jump{\boldsymbol{u}_\Omega}$ that appears at the discrete level in Section~\ref{subsec:frame-residual}.

Multiplying the rotating-frame governing equations~\eqref{eq:compact-NS-SRF} by the entropy variables $\boldsymbol{w}^{\top}$ and using~\eqref{eq:compatibility} together with the viscous splitting~\eqref{eq:viscous-splitting}, we obtain the entropy balance:
\begin{equation}
\partial_t \eta + \nabla \cdot \left( \boldsymbol{f}^{\eta,\mathrm{SRF}} - \boldsymbol{w}^{\top}\boldsymbol{F}^{\mathrm{v}} \right) = -\mathcal{D}^{\mathrm{v}} + \boldsymbol{w}^{\top} \boldsymbol{s}^{\mathrm{SRF}}.
\label{eq:entropy-balance-SRF}
\end{equation}
The viscous term retains the standard Navier--Stokes formulation, so $\mathcal{D}^{\mathrm{v}}\geq0$ carries over unchanged. The only new term is the contribution of the Coriolis source, $\boldsymbol{w}^{\top} \boldsymbol{s}^{\mathrm{SRF}}$, which does not contribute to entropy production.

\begin{lemma}[Entropy neutrality of the Coriolis source]
\label{lem:coriolis-neutral}
For the absolute-velocity rotating-frame formulation~\eqref{eq:compact-NS-SRF} with the entropy variables~\eqref{eq:entropy-vars-intro}, the Coriolis source term is entropy neutral. 
\end{lemma}
\begin{proof}
Multiplying the Coriolis source by the entropy variables~\eqref{eq:entropy-vars-intro} gives
\begin{equation}
\boldsymbol{w}^{\top} \boldsymbol{s}^{\mathrm{SRF}} = \frac{\rho \boldsymbol{u}}{p} \cdot \left(-\rho(\boldsymbol{\omega}\times \boldsymbol{u})\right) = -\frac{\rho^2}{p}\, \boldsymbol{u} \cdot (\boldsymbol{\omega}\times \boldsymbol{u}) = 0,
\label{eq:entropy-neutral-coriolis}
\end{equation}
for any $\boldsymbol{\omega}$, any admissible state $\boldsymbol{q}$, and independently of the reference point $\boldsymbol{x}_0$. The result follows from the orthogonality of $\boldsymbol{u}$ and $\boldsymbol{\omega}\times\boldsymbol{u}$.
\end{proof}
This demonstrates that the Coriolis source term does not contribute to entropy production at the continuous level. The discrete scheme must reproduce this property if it is to be entropy stable, which is the central requirement guiding the discretization in Section~\ref{sec:discrete-entropy}.

Using the entropy neutrality property~\eqref{eq:entropy-neutral-coriolis}, the Coriolis source vanishes from~\eqref{eq:entropy-balance-SRF} and only the viscous terms remain:
\begin{equation}
\partial_t \eta + \nabla \cdot \left( \boldsymbol{f}^{\eta,\mathrm{SRF}} - \boldsymbol{w}^{\top}\boldsymbol{F}^{\mathrm{v}} \right) = -\mathcal{D}^{\mathrm{v}} \leq 0,
\label{eq:entropy-balance-SRF-final}
\end{equation}
where $\mathcal{D}^{\mathrm{v}} \geq 0$ represents the viscous dissipation. Integrated over the domain, this establishes entropy stability of the rotating-frame Navier--Stokes equations~\eqref{eq:compact-NS-SRF} at the continuous level, up to boundary terms.

\section{Discretization}\label{sec:Discretization}

In this section, we present the DGSEM semi-discretization of the rotating-frame Navier--Stokes equations~\eqref{eq:compact-NS-SRF}. Here we adopt the notation present in references~\cite{gassnerBR12018,manzanero2020entropy}. We first introduce the curvilinear mapping of operators, then present the polynomial approximation and quadrature, and finally the semi-discrete weak form of the rotating-frame equations.

\subsection{Curvilinear mapping of operators}
\label{subsec:curvilinear-mapping}
Consider a partition of $\mathcal{D}$ into $K$ non-overlapping hexahedral elements, denoted by $e_k$ for $k = 1, 2, \ldots, K$. Each element $e_k$ is mapped from a reference element $E = [-1, 1]^3$ using a transfinite mapping $\boldsymbol{X}^e$. This mapping relates the physical coordinates $\boldsymbol{x} = (x^1, x^2, x^3)$ to the reference coordinates $\boldsymbol{\xi} = (\xi^1, \xi^2, \xi^3)$ through
\begin{equation}
\boldsymbol{x} = \boldsymbol{X}^e(\boldsymbol{\xi}).
\end{equation}
For simplicity, the superscript $e$ will be omitted in the subsequent expressions. From the transformation $\boldsymbol{x} = \boldsymbol{X}(\boldsymbol{\xi})$, the covariant basis vectors are defined as
\begin{equation}
\boldsymbol{a}_i = \frac{\partial \boldsymbol{X}}{\partial \xi^i}, \quad i = 1, 2, 3,
\end{equation}
and the contravariant basis vectors $\boldsymbol{a}^i$ are determined by
\begin{equation}
\boldsymbol{a}^i = \nabla \xi^i = \dfrac{1}{J}(\boldsymbol{a}_j \times \boldsymbol{a}_k  ), \quad (i,j,k) \,\, \text{cyclic},
\label{eq:contravariant-bases}
\end{equation}
where $J$ is the Jacobian determinant of the mapping given by
\begin{equation}
J = \boldsymbol{a}_1 \cdot (\boldsymbol{a}_2 \times \boldsymbol{a}_3).
\end{equation}
The operators are transformed from physical space into the reference coordinates via the metric matrix $\mathcal{M}$, so that the divergence and gradient operators become
\begin{align}
\nabla\cdot \boldsymbol{f} = \frac{1}{J} \nabla_\xi \cdot \left(\mathcal{M}^{\top}\boldsymbol{f}\right), \quad
\nabla {f} = \frac{1}{J}  \mathcal{M} \nabla_\xi {f}, \quad
\nabla \boldsymbol{f} = \frac{1}{J} \mathcal{M}  \nabla_\xi \boldsymbol{f},
\label{eq:Operators}
\end{align}
for a vector field $\boldsymbol{f}$ and a scalar field $f$, where $\mathcal{M} = (J \boldsymbol{a}^1, J \boldsymbol{a}^2, J \boldsymbol{a}^3 )$. The extension to block operators on block entries of size $n$, where $n$ is the number of equations, is then readily available by extending the definition of the metric matrix instead to be
\begin{equation}
\mathcal M_n = \left(\begin{array}{ccc}
Ja^{1}_{1}\boldsymbol{I}_{n} & Ja^{2}_{1}\boldsymbol{I}_{n} & Ja^{3}_{1}\boldsymbol{I}_{n}\\
Ja^{1}_{2}\boldsymbol{I}_{n} & Ja^{2}_{2}\boldsymbol{I}_{n} & Ja^{3}_{2}\boldsymbol{I}_{n}\\
Ja^{1}_{3}\boldsymbol{I}_{n} & Ja^{2}_{3}\boldsymbol{I}_{n} & Ja^{3}_{3}\boldsymbol{I}_{n}\end{array}\right).
\label{eq:metrics:metrics-matrix}
\end{equation}
The operator transformations in~\eqref{eq:Operators} remain valid under this extension. This block-type formulation proves useful for handling systems of equations.

\subsection{Polynomial approximation and DGSEM formulation}
\label{subsec:DGSEM}
Within each element, the unknown vector variables $\boldsymbol{q}$ are approximated as an order-$P$ polynomial, which is allowed to vary from element to element:
\begin{equation}
  \boldsymbol{q}(\boldsymbol{\xi},t) = \sum_{i,j,k=0}^{P} \boldsymbol{q}_{ijk}(t) \, l_i(\xi^1) \, l_j(\xi^2) \, l_k(\xi^3),
  \label{eq:interp}
\end{equation}
where the Lagrange polynomials
\begin{equation}
l_i(\xi) = \prod_{\substack{j=0\\j\neq i}}^{P}\frac{\xi-\xi_j}{\xi_i-\xi_j},
\end{equation}
are defined at Gauss--Lobatto nodes $\{\xi_i\}_{i=0}^{P}$. With quadrature collocated at the Gauss--Lobatto nodes, the resulting derivative matrix satisfies the summation-by-parts (SBP) property, which allows us to discretely mirror the continuous stability framework and establish a discrete entropy law, as detailed in Section~\ref{sec:discrete-entropy}. The polynomial approximation is written with the same symbol as the exact solution, and which of the two is meant is clear from context.

Both geometry and metric terms are interpolated in $\mathbb{P}^P$. The metric identities for the contravariant coordinate vectors
\begin{equation}
  \sum_{i=1}^{3}\frac{\partial (J\, a^i_n)}{\partial \xi^i} = 0,\quad n=1,2,3,
  \label{eq:metric-identities}
\end{equation}
ensure that discrete free-stream preservation holds. However, they do not hold discretely if the contravariant vectors are constructed according to~\eqref{eq:contravariant-bases}, since for a degree-$P$ mapping the product $\boldsymbol{a}_j\times \boldsymbol{a}_k$ is a polynomial of degree up to $2P$ in each reference coordinate and therefore does not lie in $\mathbb{P}^P$. Therefore, the discrete contravariant bases are constructed as~\cite{kopriva2006}
\begin{equation}
 J a^{i}_{n} = -\hat{\boldsymbol{x}}_i \cdot\nabla_{\xi}\times\left(\mathbb{I}^{P}\left(\boldsymbol{X}_{l}\nabla_{\xi}\boldsymbol{X}_{m}\right)\right)\in\mathbb{P}^{P},~~~i=1,2,3,~~n=1,2,3,~~(n,m,l)\text{ cyclic},
\label{eq:dg:contravariant-basis}
\end{equation}
where $\mathbb{I}^P$ denotes the polynomial interpolation operator.

Volume integrals are approximated using tensor-product Gauss--Lobatto quadratures defined on the same Gauss--Lobatto nodes. This results in a discrete inner product on the reference element $E$ defined as
\begin{equation}
\langle f,g \rangle_{E,P} \coloneqq \sum_{m,n,l=0}^{P} w_m\,w_n\,w_l \, f_{mnl}\, g_{mnl}
\approx \int_E f\,g \, d\boldsymbol{\xi},
\end{equation}
where $\{w_m\}_{m=0}^P$ are the Gauss--Lobatto quadrature weights. Surface integrals are approximated in the same way.

\subsection{Spatial discretization}
\label{subsec:spatial-discretization}
With the DGSEM discretization framework established, we can now construct the discrete equivalent of the rotating-frame formulation. Following the notation in~\cite{gassnerWintersKopriva2016}, we proceed by expressing the compact rotating-frame Navier--Stokes equations~\eqref{eq:compact-NS-SRF} in component form. With the state vector $\boldsymbol{q} = (\rho, \rho u_1, \rho u_2, \rho u_3, \rho E)^{\top}$, the inviscid fluxes $\boldsymbol{F}^{\mathrm{SRF}}(\boldsymbol{q},\boldsymbol{x})=(\boldsymbol{F}^{\mathrm{SRF}}_1, \boldsymbol{F}^{\mathrm{SRF}}_2, \boldsymbol{F}^{\mathrm{SRF}}_3)$ are
\begin{equation}
\boldsymbol{F}^{\mathrm{SRF}}_i(\boldsymbol{q}, \boldsymbol{x}) =
\begin{pmatrix}
\rho u_{r,i} \\
\rho u_{r,i} u_1 + p\,\delta_{i1} \\
\rho u_{r,i} u_2 + p\,\delta_{i2} \\
\rho u_{r,i} u_3 + p\,\delta_{i3} \\
\rho E u_{r,i} + p u_i
\end{pmatrix}, \quad i=1,2,3,
\end{equation}
where $\delta_{ij}$ is the Kronecker delta, the viscous fluxes $\boldsymbol{F}^{\mathrm{v}}=(\boldsymbol{F}^{\mathrm{v}}_1, \boldsymbol{F}^{\mathrm{v}}_2, \boldsymbol{F}^{\mathrm{v}}_3)$ are
\begin{equation}
\boldsymbol{F}^{\mathrm{v}}_i =
\begin{pmatrix}
0 \\
\tau_{1i} \\
\tau_{2i} \\
\tau_{3i} \\
\tau_{ji} u_j - (j_h)_i
\end{pmatrix}, \quad i=1,2,3,
\end{equation}
and the Coriolis source term $\boldsymbol{s}^{\mathrm{SRF}}(\boldsymbol{q})$ is
\begin{equation}
\boldsymbol{s}^{\mathrm{SRF}}(\boldsymbol{q}) =
\begin{pmatrix}
0 \\
-\rho (\omega_2 u_3 - \omega_3 u_2) \\
-\rho (\omega_3 u_1 - \omega_1 u_3) \\
-\rho (\omega_1 u_2 - \omega_2 u_1) \\
0
\end{pmatrix}.
\end{equation}
The viscous fluxes depend on the gradients of the solution through the stress tensor and heat flux. Following the entropy-stable BR1 treatment~\cite{bassiRebay1997,gassnerBR12018}, we evaluate these gradients from the entropy variables $\boldsymbol{w}$ defined in~\eqref{eq:entropy-vars-intro}. We therefore rewrite~\eqref{eq:compact-NS-SRF}, which contains a second-order viscous operator, as a system of two first-order equations by introducing the auxiliary gradient variable $\boldsymbol{G} = \nabla \boldsymbol{w}$, so that
\begin{equation}
\begin{aligned}
    \partial_t \boldsymbol{q} &+ \nabla \cdot \boldsymbol{F}^{\mathrm{SRF}} (\boldsymbol{q},\boldsymbol{x}) = \nabla \cdot \boldsymbol{F}^{\mathrm{v}} (\boldsymbol{G}) + \boldsymbol{s}^{\mathrm{SRF}}(\boldsymbol{q}), \\
    \boldsymbol{G} &= \nabla \boldsymbol{w}.
\end{aligned}
\label{eq:1storderSRF-system}
\end{equation}
By transforming the above set of equations to the reference space using~\eqref{eq:Operators}, multiplying with test functions $\boldsymbol{\phi}_q$ and $\boldsymbol{\Phi}_g$, inserting the discontinuous polynomial approximation~\eqref{eq:interp}, and integrating by parts, we arrive at the discrete weak form:
\begin{equation}
\begin{split}
 \langle J \partial_t \boldsymbol{q} , \boldsymbol{\phi}_q \rangle_{E,P}
&+\int\limits_{\partial E, P} \boldsymbol{\phi}_q^{\top} \, \mathcal{M}_5^{\top} \left( \boldsymbol{F}^{\mathrm{SRF},*} - \boldsymbol{F}^{\mathrm{v},*} \right) \cdot \hat{\boldsymbol{n}} \, dS_{\xi}
-  \langle \mathcal{M}_5^{\top} \boldsymbol{F}^{\mathrm{SRF}} , \nabla_\xi \boldsymbol{\phi}_q   \rangle_{E,P} \\
&= - \langle \mathcal{M}_5^{\top} \boldsymbol{F}^{\mathrm{v}} , \nabla_\xi \boldsymbol{\phi}_q   \rangle_{E,P}
+ \langle J \boldsymbol{s}^{\mathrm{SRF}}, \boldsymbol{\phi}_q  \rangle_{E,P}, \\[4pt]
 \langle J \boldsymbol{G}, \boldsymbol{\Phi}_g  \rangle_{E,P}
&=\int\limits_{\partial E, P} \boldsymbol{w}^{*,\top} \left( \mathcal{M}_5 \boldsymbol{\Phi}_g \right) \cdot  \hat{\boldsymbol{n}} \, dS_{\xi}
- \langle \boldsymbol{w}, \nabla_{\xi} \cdot \left( \mathcal{M}_5 \boldsymbol{\Phi}_g \right)  \rangle_{E,P},
\end{split}
\label{eq:discrete-weak-form-SRF}
\end{equation}
where $\hat{\boldsymbol{n}}$ is the unit normal and $dS_{\xi}$ is the surface differential on each face of the reference element $E$. The semi-discrete formulation is completed by introducing numerical fluxes to enforce inter-element coupling. The star superscripts refer to numerical fluxes for the inviscid and viscous terms. The inviscid numerical flux $\boldsymbol{F}^{\mathrm{SRF},*}$ is either the entropy-conserving two-point flux constructed in Section~\ref{sec:discrete-entropy} or that flux augmented with interface dissipation, such as a Roe or Lax--Friedrichs flux, and the viscous coupling follows the BR1 scheme. The entropy properties of the resulting scheme are established in Section~\ref{sec:discrete-entropy}.

\section{Discrete Entropy Analysis}
\label{sec:discrete-entropy}
In this section, we establish semi-discrete entropy stability on straight-sided elements of polynomial degree $P\geq3$. The discrete scheme must preserve the key properties established in Section~\ref{sec:continuous-entropy}, particularly the entropy neutrality of the Coriolis source term. The viscous terms are discretized with the BR1 scheme, whose entropy stability on Gauss--Lobatto nodes is known~\cite{gassnerBR12018} and is not affected by the change of frame, so the analysis concerns the inviscid terms and the Coriolis source. We first construct the entropy-conserving numerical flux, then the split-form volume discretization, show that the residual the flux leaves inside an element makes no net contribution to the entropy balance, and finally combine these results into a semi-discrete entropy statement.

\subsection{Entropy-conserving numerical fluxes}
\label{subsec:numerical-fluxes}
We introduce the standard DG notation for interface operators: the jump operator $\jump{\cdot} = (\cdot)_R - (\cdot)_L$ denotes the difference across an interface, and the average operator $\aver{\cdot} = \frac{1}{2}((\cdot)_L + (\cdot)_R)$ denotes the arithmetic mean, where subscripts $L$ and $R$ refer to left and right states at the interface. Additionally, define the logarithmic mean:
\begin{equation}
    \aver{a}_{\ln} = \dfrac{ a_L - a_R }{ \ln(a_L) - \ln(a_R)}.
\end{equation}
To ensure entropy conservation, the numerical fluxes must satisfy the discrete analogue of the entropy balance. Following \textcite{tadmor1987numerical}, a consistent, symmetric two-point flux $\boldsymbol{F}^{*}(\boldsymbol{q}_L,\boldsymbol{q}_R)$ is entropy conserving if it satisfies, componentwise,
\begin{equation}
\jump{\boldsymbol{w}}^{\top} \boldsymbol{F}^{*}_i = \jump{\psi_i}, \quad i=1,2,3,
\label{eq:entropy-conservation-condition}
\end{equation}
Following \textcite{chandrashekar2013} and \textcite{ranocha2018comparison}, we construct an entropy-conserving inviscid numerical flux for the rotating-frame formulation. It satisfies~\eqref{eq:entropy-conservation-condition} wherever the frame velocity is continuous, $\jump{\boldsymbol{u}_\Omega}=0$, that is, at element interfaces. The case of two nodes within an element is treated in Section~\ref{subsec:frame-residual}. The flux reads
\begin{equation}
\boldsymbol{F}^{\mathrm{SRF},*}_i(\boldsymbol{q}_L,\boldsymbol{q}_R) =
\begin{pmatrix}
\aver{\rho}_{\ln}\,\aver{u_{r,i}} \\[6pt]
\aver{\rho}_{\ln}\,\aver{u_{r,i}}\,\aver{\boldsymbol{u}} + p_{\mathrm{num}}\,\boldsymbol{e}_i \\[6pt]
\aver{\rho}_{\ln}\,\aver{u_{r,i}}\,h_{\mathrm{num}} + p_{\mathrm{num}}\, \aver{u_{\Omega,i}}
\end{pmatrix}, \quad i=1,2,3,
\label{eq:entropy-flux-SRF}
\end{equation}
where $\boldsymbol{e}_i$ is the $i$-th Cartesian unit vector, and $h_{\mathrm{num}}$ and $p_{\mathrm{num}}$ are the numerical enthalpy and numerical pressure, defined in Appendix~\ref{app:flux-derivation} together with the full derivation. The flux reduces to that of \textcite{chandrashekar2013} when $\boldsymbol{\omega}=\boldsymbol{0}$.

For the viscous terms we employ the BR1 scheme~\cite{bassiRebay1997,gassnerBR12018}, for which both the viscous flux and the entropy-variable traces are arithmetic averages,
\begin{equation}
\boldsymbol{F}^{\mathrm{v},*}_i = \aver{\boldsymbol{F}^{\mathrm{v}}_i}, \qquad
\boldsymbol{w}^{*} = \aver{\boldsymbol{w}}, \qquad i=1,2,3.
\label{eq:BR1-traces}
\end{equation}
The viscous fluxes are unchanged by the change of frame, and BR1 with these traces is known to be entropy stable on Gauss--Lobatto nodes~\cite{gassnerBR12018}.

\subsection{Split-form volume discretization}
\label{subsec:split-form}
The entropy-conserving numerical flux~\eqref{eq:entropy-flux-SRF} alone does not guarantee discrete entropy stability. The volume term of the weak form~\eqref{eq:discrete-weak-form-SRF} must also be discretized with a two-point flux, through the standard flux-differencing procedure~\cite{gassnerWintersKopriva2016}. Although this procedure is well established, we review its derivation step by step, because the intermediate forms and properties are used again in Section~\ref{subsec:frame-residual}. Flux differencing replaces a discrete derivative of the flux, whereas the weak form~\eqref{eq:discrete-weak-form-SRF} has the derivative on the test function. The steps below move it onto the flux by an exact rewriting, and only the final flux-differencing substitution changes the scheme.

Owing to the tensor-product structure, we follow the first reference direction only, treating the indices and weights of the other two as spectators that are suppressed and restored at the end. Gauss--Lobatto quadrature, collocated at the solution nodes, replaces the inner product by a weighted nodal sum,
\begin{equation}
\bigl\langle \mathcal{M}_5^{\top}\boldsymbol{F}^{\mathrm{SRF}},
\partial_{\xi^1}\boldsymbol{\phi}_q \bigr\rangle_{P}
= \sum_{i=0}^{P} w_i \,\bigl(\partial_{\xi^1}\boldsymbol{\phi}_q\bigr)_i^{\top}
\bigl(\mathcal{M}_5^{\top}\boldsymbol{F}^{\mathrm{SRF}}\bigr)^{1}_{i} .
\label{eq:deriv-step1}
\end{equation}

On the tensor-product basis, the reference derivative is the one-dimensional derivative matrix $D_{im}=l_m'(\xi_i)$ acting on its own index,
\begin{equation}
\bigl(\partial_{\xi^1}\boldsymbol{\phi}_q\bigr)_i=\sum_{m=0}^{P} D_{im}\,\boldsymbol{\phi}_{q,m},
\label{eq:deriv-dmat}
\end{equation}
where the derivative matrix annihilates constants and therefore has zero row sums,
\begin{equation}
\sum_{l=0}^{P} D_{il}=0 ,
\label{eq:D-constants}
\end{equation}
mirroring the continuous derivative. Writing the derivative as a matrix allows the summation-by-parts property below, which is a statement about $D$, to be applied. With~\eqref{eq:deriv-dmat}, the right-hand side of~\eqref{eq:deriv-step1} becomes
\begin{equation}
\sum_{i=0}^{P} w_i \,\bigl(\partial_{\xi^1}\boldsymbol{\phi}_q\bigr)_i^{\top}
\bigl(\mathcal{M}_5^{\top}\boldsymbol{F}^{\mathrm{SRF}}\bigr)^{1}_{i}
= \sum_{i=0}^{P}\sum_{m=0}^{P} w_i\, D_{im}\,\boldsymbol{\phi}_{q,m}^{\top}
\bigl(\mathcal{M}_5^{\top}\boldsymbol{F}^{\mathrm{SRF}}\bigr)^{1}_{i} .
\label{eq:deriv-step2}
\end{equation}

In~\eqref{eq:deriv-step2} the derivative still acts on the test function rather than on the flux, as flux differencing requires. Integrating back by parts with the summation-by-parts property of the Gauss--Lobatto derivative matrix moves the derivative onto the flux and recovers the strong form of the volume term,
\begin{equation}
w_i D_{im} + w_m D_{mi} = B_{im},
\qquad B=\mathrm{diag}(-1,0,\dots,0,1),
\label{eq:deriv-sbp}
\end{equation}
in which $B$ evaluates a quantity at the two endpoints of the reference line with opposite signs and therefore produces the surface term. Substituting $w_iD_{im}=B_{im}-w_mD_{mi}$ into~\eqref{eq:deriv-step2}, and using that $B$ is diagonal so that only $m=i$ survives in its term,
\begin{equation}
\sum_{i=0}^{P}\sum_{m=0}^{P} w_i\, D_{im}\,\boldsymbol{\phi}_{q,m}^{\top}
\bigl(\mathcal{M}_5^{\top}\boldsymbol{F}^{\mathrm{SRF}}\bigr)^{1}_{i}
= \sum_{i=0}^{P} B_{ii}\,\boldsymbol{\phi}_{q,i}^{\top}
\bigl(\mathcal{M}_5^{\top}\boldsymbol{F}^{\mathrm{SRF}}\bigr)^{1}_{i}
- \sum_{i=0}^{P}\sum_{m=0}^{P} w_m\, D_{mi}\,\boldsymbol{\phi}_{q,m}^{\top}
\bigl(\mathcal{M}_5^{\top}\boldsymbol{F}^{\mathrm{SRF}}\bigr)^{1}_{i} .
\label{eq:deriv-step3}
\end{equation}
Since $B_{ii}$ vanishes except at $i=0$ and $i=P$, the first sum is supported on the two ends of the line and is the surface contribution. In the second sum the derivative matrix now carries the summation index first, as $D_{mi}$, so it acts on the flux rather than on the test function.

For clarity, the summation indices are then renamed, $m\to i$ and $i\to l$, which shows the derivative matrix acting on the flux at node $i$. The surface sum is unaffected, and the right-hand side of~\eqref{eq:deriv-step3} becomes
\begin{equation}
\begin{split}
&\sum_{i=0}^{P} B_{ii}\,\boldsymbol{\phi}_{q,i}^{\top}
\bigl(\mathcal{M}_5^{\top}\boldsymbol{F}^{\mathrm{SRF}}\bigr)^{1}_{i}
- \sum_{i=0}^{P}\sum_{m=0}^{P} w_m\, D_{mi}\,\boldsymbol{\phi}_{q,m}^{\top}
\bigl(\mathcal{M}_5^{\top}\boldsymbol{F}^{\mathrm{SRF}}\bigr)^{1}_{i} \\
&\qquad= \sum_{i=0}^{P} B_{ii}\,\boldsymbol{\phi}_{q,i}^{\top}
\bigl(\mathcal{M}_5^{\top}\boldsymbol{F}^{\mathrm{SRF}}\bigr)^{1}_{i}
- \sum_{i=0}^{P} w_i\, \boldsymbol{\phi}_{q,i}^{\top} \sum_{l=0}^{P} D_{il}\,
\bigl(\mathcal{M}_5^{\top}\boldsymbol{F}^{\mathrm{SRF}}\bigr)^{1}_{l} .
\end{split}
\label{eq:deriv-step4}
\end{equation}
Equation~\eqref{eq:deriv-step4} is this strong form, with the derivative matrix acting on the flux. Flux differencing could not have been applied to~\eqref{eq:deriv-step1}.

Up to this point every step has been an exact rewriting. By~\eqref{eq:metrics:metrics-matrix} the first block of $\mathcal{M}_5^{\top}\boldsymbol{F}^{\mathrm{SRF}}$ is the contravariant flux
\begin{equation}
\bigl(\mathcal{M}_5^{\top} \boldsymbol{F}^{\mathrm{SRF}}\bigr)^{1}_{i}
= \bigl(J\boldsymbol{a}^{1}\bigr)_{i}\cdot\boldsymbol{F}^{\mathrm{SRF}}_{i}.
\label{eq:deriv-unfold}
\end{equation}

The split form replaces the discrete derivative of the one-point flux in~\eqref{eq:deriv-step4} by a two-point one, evaluated between the node and its partner in the differentiated direction and with the metrics averaged between them,
\begin{equation}
\sum_{l=0}^{P} D_{il}\,\bigl(J\boldsymbol{a}^{1}\bigr)_{l}\cdot\boldsymbol{F}^{\mathrm{SRF}}_{l}
\;\longmapsto\;
2\sum_{l=0}^{P} D_{il}\,
\aver{J\boldsymbol{a}^{1}}\cdot\boldsymbol{F}^{\mathrm{SRF},*}(\boldsymbol{q}_{i},\boldsymbol{q}_{l}),
\label{eq:deriv-fluxdiff}
\end{equation}
where $\aver{J\boldsymbol{a}^{1}}=\tfrac12\bigl[(J\boldsymbol{a}^{1})_{i}+(J\boldsymbol{a}^{1})_{l}\bigr]$. Any consistent, symmetric two-point flux may be used in~\eqref{eq:deriv-fluxdiff}, and the entropy-conserving flux~\eqref{eq:entropy-flux-SRF} is such a flux. With~\eqref{eq:deriv-unfold} and~\eqref{eq:deriv-fluxdiff},
\begin{equation}
\begin{split}
\bigl\langle \mathcal{M}_5^{\top}\boldsymbol{F}^{\mathrm{SRF}},
\partial_{\xi^1}\boldsymbol{\phi}_q \bigr\rangle_{P}
&= \sum_{i=0}^{P} B_{ii}\,\boldsymbol{\phi}_{q,i}^{\top}
\bigl(J\boldsymbol{a}^{1}\bigr)_{i}\cdot\boldsymbol{F}^{\mathrm{SRF}}_{i} \\
&\quad - 2\sum_{i=0}^{P} w_i\, \boldsymbol{\phi}_{q,i}^{\top} \sum_{l=0}^{P} D_{il}\,
\aver{J\boldsymbol{a}^{1}}\cdot\boldsymbol{F}^{\mathrm{SRF},*}(\boldsymbol{q}_{i},\boldsymbol{q}_{l}),
\end{split}
\label{eq:split-volume-1d}
\end{equation}
which is the split-form volume discretization along one reference direction. Reinstating the two spectator indices and their weights in each direction and summing the three copies of~\eqref{eq:split-volume-1d},
\begin{equation}
\begin{split}
\left\langle \mathcal{M}_5^{\top} \boldsymbol{F}^{\mathrm{SRF}} , \nabla_\xi \boldsymbol{\phi}_q \right\rangle_{E,P}
&= \sum_{i,j,k=0}^{P} \boldsymbol{\phi}_{q,ijk}^{\top} \Bigl[
   w_j w_k\, B_{ii}\, \bigl(J\boldsymbol{a}^{1}\bigr)_{ijk}\cdot\boldsymbol{F}^{\mathrm{SRF}}_{ijk}
 + w_i w_k\, B_{jj}\, \bigl(J\boldsymbol{a}^{2}\bigr)_{ijk}\cdot\boldsymbol{F}^{\mathrm{SRF}}_{ijk} \\
&\qquad\qquad\qquad
 + w_i w_j\, B_{kk}\, \bigl(J\boldsymbol{a}^{3}\bigr)_{ijk}\cdot\boldsymbol{F}^{\mathrm{SRF}}_{ijk}
\Bigr] \\[6pt]
&\quad - \sum_{i,j,k=0}^{P} w_i w_j w_k\, \boldsymbol{\phi}_{q,ijk}^{\top} \sum_{l=0}^{P} 2 \Bigl[
   D_{il}\, \aver{J\boldsymbol{a}^{1}}\cdot\boldsymbol{F}^{\mathrm{SRF},*}(\boldsymbol{q}_{ijk},\boldsymbol{q}_{ljk}) \\
&\qquad\qquad\qquad\qquad\qquad\qquad
 + D_{jl}\, \aver{J\boldsymbol{a}^{2}}\cdot\boldsymbol{F}^{\mathrm{SRF},*}(\boldsymbol{q}_{ijk},\boldsymbol{q}_{ilk}) \\
&\qquad\qquad\qquad\qquad\qquad\qquad
 + D_{kl}\, \aver{J\boldsymbol{a}^{3}}\cdot\boldsymbol{F}^{\mathrm{SRF},*}(\boldsymbol{q}_{ijk},\boldsymbol{q}_{ijl})
\Bigr].
\end{split}
\label{eq:split-volume}
\end{equation}

% The surface and volume sums can be folded into a single one by absorbing the former into the derivative matrix, which is how the scheme is implemented in HORSES3D; that form is given in Appendix~\ref{app:split-operator}.

\subsection{Entropy neutrality of the frame-velocity residual}
\label{subsec:frame-residual}
The flux~\eqref{eq:entropy-flux-SRF} was derived in Appendix~\ref{app:flux-derivation} with the hypothesis that $\jump{\boldsymbol{u}_\Omega}=0$. Since $\jump{\boldsymbol{u}_\Omega}=\boldsymbol{\omega}\times\jump{\boldsymbol{x}}$, that hypothesis is valid across an element interface, where $\jump{\boldsymbol{x}}=0$, but not between two nodes of an element when evaluating the split-form volume operator~\eqref{eq:split-volume}. We hence define the residual $r_i$, which measures the violation of the entropy condition~\eqref{eq:entropy-conservation-condition},
\begin{equation}
r_i := \jump{\boldsymbol{w}}^{\top} \boldsymbol{F}^{\mathrm{SRF},*}_i - \jump{\psi^{\mathrm{SRF}}_i}.
\label{eq:pairwise-residual}
\end{equation}

Retaining $\jump{\boldsymbol{u}_\Omega}$ in the derivation of the flux one arrives at
\begin{equation}
r_i = \aver{\rho}\,\jump{u_{\Omega,i}} ,
\label{eq:residual-value}
\end{equation}
whose detailed derivation is presented in Appendix~\ref{app:frame-residual}. The residual is therefore proportional to $\jump{\boldsymbol{x}}$, which confirms that it vanishes at an interface and leaves only the interior of an element to treat. Written as $\jump{\boldsymbol{w}}^{\top}\boldsymbol{F}^{\mathrm{SRF},*}_i=\jump{\psi^{\mathrm{SRF}}_i}+\aver{\rho}\jump{u_{\Omega,i}}$, the condition is the rotating-frame analogue of the generalized entropy condition of \textcite{schnuecke2020entropy} on moving meshes, where the grid velocity leaves a residual of the same kind and its contribution is cancelled by the time derivative of the Jacobian. On a fixed mesh this term is not available. The remainder of this section shows that, although $r_i$ is in general non-zero for pairs of nodes there, it makes no net contribution to the entropy balance on straight-sided elements for $P\geq3$. What enters the entropy balance is not $r_i$ itself but its contraction with the split-form operator, and on straight-sided elements we show that that contraction vanishes.

\subsubsection{Reduction of the residual entropy condition}
The residual~\eqref{eq:pairwise-residual} is defined for each pair of nodes, but it enters the semi-discrete entropy balance only through the volume term of the split form~\eqref{eq:split-volume-1d} contracted with the entropy variables. The goal of this subsection is to isolate that entropy contribution of the residual, the quantity $\mathcal{R}$ in~\eqref{eq:R-def}.

As in Section~\ref{subsec:split-form} the three directions are independent until the very last step, so the reduction is carried out along the first, with the indices $j,k$ of the other two directions and their weights $w_jw_k$ suppressed. Equation~\eqref{eq:split-volume-1d} holds for any test function. Substituting $\boldsymbol{\phi}_q=\boldsymbol{w}$, understood as the polynomial interpolant $\mathbb{I}^P(\boldsymbol{w})$ of the entropy variables at the Gauss--Lobatto nodes, and changing sign,
\begin{equation}
\begin{split}
\mathcal{V} &:= -\bigl\langle \mathcal{M}_5^{\top}\boldsymbol{F}^{\mathrm{SRF}},
\partial_{\xi^1}\boldsymbol{w}\bigr\rangle_{P} \\
&= 2\sum_{i=0}^{P} w_i\,\boldsymbol{w}_{i}^{\top} \sum_{l=0}^{P}
   D_{il}\,\aver{J\boldsymbol{a}^{1}}\cdot\boldsymbol{F}^{\mathrm{SRF},*}
 - \sum_{i=0}^{P} B_{ii}\,\boldsymbol{w}_{i}^{\top}
   \bigl(J\boldsymbol{a}^{1}\bigr)_{i}\cdot\boldsymbol{F}^{\mathrm{SRF}}_{i}.
\end{split}
\label{eq:V-start}
\end{equation}

In~\eqref{eq:V-start} the entropy variables appear only at the node $i$, whereas the entropy condition involves their jump $\jump{\boldsymbol{w}}$ between the two nodes $i$ and $l$. The next two steps rewrite the volume term in terms of this jump. In the first sum, the factor two is written as two copies of the sum, and in the second copy the summation indices are exchanged, $i\leftrightarrow l$. Since $\aver{J\boldsymbol{a}^{1}}$ and $\boldsymbol{F}^{\mathrm{SRF},*}$ are symmetric in $i$ and $l$, this gives
\begin{equation}
2\sum_{i,l} w_i\,D_{il}\,\boldsymbol{w}_{i}^{\top}
\bigl(\aver{J\boldsymbol{a}^{1}}\cdot\boldsymbol{F}^{\mathrm{SRF},*}\bigr)
= \sum_{i,l} \bigl(w_iD_{il}\,\boldsymbol{w}_{i}^{\top}
+ w_lD_{li}\,\boldsymbol{w}_{l}^{\top}\bigr)
\bigl(\aver{J\boldsymbol{a}^{1}}\cdot\boldsymbol{F}^{\mathrm{SRF},*}\bigr).
\label{eq:V-relabel}
\end{equation}

Substituting the summation-by-parts property~\eqref{eq:deriv-sbp} entrywise, $w_lD_{li}=B_{il}-w_iD_{il}$, the two copies combine into a jump and a second boundary term,
\begin{equation}
\begin{split}
&\sum_{i,l} \bigl(w_iD_{il}\,\boldsymbol{w}_{i}^{\top}
+ w_lD_{li}\,\boldsymbol{w}_{l}^{\top}\bigr)
\bigl(\aver{J\boldsymbol{a}^{1}}\cdot\boldsymbol{F}^{\mathrm{SRF},*}\bigr) \\
&\qquad= -\sum_{i,l} w_i\,D_{il}\,\jump{\boldsymbol{w}}^{\top}
\bigl(\aver{J\boldsymbol{a}^{1}}\cdot\boldsymbol{F}^{\mathrm{SRF},*}\bigr)
+ \sum_{i} B_{ii}\,\boldsymbol{w}_{i}^{\top}
\bigl(J\boldsymbol{a}^{1}\bigr)_{i}\cdot\boldsymbol{F}^{\mathrm{SRF}}_{i}.
\end{split}
\label{eq:V-sbp}
\end{equation}

The boundary term of~\eqref{eq:V-sbp} is exactly the surface term subtracted in~\eqref{eq:V-start}, so the two cancel, leaving
\begin{equation}
\mathcal{V} = -\sum_{i=0}^{P} w_i \sum_{l=0}^{P}
D_{il}\,\jump{\boldsymbol{w}}^{\top}
\bigl(\aver{J\boldsymbol{a}^{1}}\cdot\boldsymbol{F}^{\mathrm{SRF},*}\bigr).
\label{eq:V-jump}
\end{equation}

The entries of $\aver{J\boldsymbol{a}^{1}}$ are scalars multiplying each physical-direction block and commute with the contraction, so substituting the residual~\eqref{eq:pairwise-residual} yields
\begin{equation}
\mathcal{V} = -\sum_{i=0}^{P} w_i \sum_{l=0}^{P}
D_{il}\,\aver{J\boldsymbol{a}^{1}}\cdot
\bigl(\jump{\boldsymbol{\psi}^{\mathrm{SRF}}}+\boldsymbol{r}\bigr).
\label{eq:V-split}
\end{equation}

Equation~\eqref{eq:V-split} separates the volume term into a contribution of the entropy potential and a contribution of the residual, $\mathcal{V}=\mathcal{V}_{\psi}+\mathcal{V}_{r}$, with
\begin{equation}
\mathcal{V}_{\psi} = -\sum_{i=0}^{P} w_i \sum_{l=0}^{P} D_{il}\,\aver{J\boldsymbol{a}^{1}}\cdot\jump{\boldsymbol{\psi}^{\mathrm{SRF}}},
\qquad
\mathcal{V}_{r} = -\sum_{i=0}^{P} w_i \sum_{l=0}^{P} D_{il}\,\aver{J\boldsymbol{a}^{1}}\cdot\boldsymbol{r}.
\label{eq:V-parts}
\end{equation}
The first contribution is present for any entropy-conserving flux, and its treatment on curvilinear meshes is standard~\cite{gassnerWintersKopriva2016}. The second contribution arises from the frame velocity and is specific to the rotating frame.

\paragraph{Entropy-potential contribution.}
 Substituting the product-jump identity $\aver{a}\jump{b}=\jump{ab}-\aver{b}\jump{a}$ into $\mathcal{V}_{\psi}$,
\begin{equation}
\mathcal{V}_{\psi} = \sum_{i=0}^{P} w_i \sum_{l=0}^{P} D_{il}\,\aver{\boldsymbol{\psi}^{\mathrm{SRF}}}\cdot\jump{J\boldsymbol{a}^{1}}
- \sum_{i=0}^{P} w_i \sum_{l=0}^{P} D_{il}\,\jump{J\boldsymbol{a}^{1}\cdot\boldsymbol{\psi}^{\mathrm{SRF}}}.
\label{eq:V-three}
\end{equation}
We treat the two sums in turn. Summing the summation-by-parts property~\eqref{eq:deriv-sbp} over $i$ gives $\sum_i w_iD_{il}+w_l\sum_i D_{li}=\sum_i B_{il}=B_{ll}$, and the second sum on the left vanishes by~\eqref{eq:D-constants}, so that the weighted column sums of $D$ are
\begin{equation}
\sum_{i=0}^{P} w_i D_{il} = B_{ll}.
\label{eq:col-sums}
\end{equation}

In the first term, expanding out the average and the jump, gives four sums,
\begin{equation}
\begin{split}
\sum_{i=0}^{P} w_i \sum_{l=0}^{P} D_{il}\,\aver{\boldsymbol{\psi}^{\mathrm{SRF}}}\cdot\jump{J\boldsymbol{a}^{1}}
&= \tfrac12\sum_{i,l} w_iD_{il}\,\boldsymbol{\psi}_i\cdot(J\boldsymbol{a}^{1})_l
- \tfrac12\sum_{i,l} w_iD_{il}\,\boldsymbol{\psi}_i\cdot(J\boldsymbol{a}^{1})_i \\
&\quad+ \tfrac12\sum_{i,l} w_iD_{il}\,\boldsymbol{\psi}_l\cdot(J\boldsymbol{a}^{1})_l
- \tfrac12\sum_{i,l} w_iD_{il}\,\boldsymbol{\psi}_l\cdot(J\boldsymbol{a}^{1})_i .
\end{split}
\label{eq:Vpsi-2-four}
\end{equation}
The first sum is $\tfrac12\sum_i w_i\,\boldsymbol{\psi}_i\cdot\sum_l D_{il}(J\boldsymbol{a}^{1})_l$. The second vanishes by~\eqref{eq:D-constants}. By~\eqref{eq:col-sums}, the third is $\tfrac12\sum_l B_{ll}\,\boldsymbol{\psi}_l\cdot(J\boldsymbol{a}^{1})_l$. In the fourth, the summation-by-parts property~\eqref{eq:deriv-sbp} in the form $w_iD_{il}=B_{il}-w_lD_{li}$ gives
\begin{equation}
- \tfrac12\sum_{i,l} w_iD_{il}\,\boldsymbol{\psi}_l\cdot(J\boldsymbol{a}^{1})_i
= -\tfrac12\sum_{i} B_{ii}\,\boldsymbol{\psi}_i\cdot(J\boldsymbol{a}^{1})_i
+ \tfrac12\sum_{l} w_l\,\boldsymbol{\psi}_l\cdot\sum_{i} D_{li}(J\boldsymbol{a}^{1})_i ,
\label{eq:Vpsi-2-fourth}
\end{equation}
where $B$ being diagonal leaves only $l=i$ in its term. The boundary part of~\eqref{eq:Vpsi-2-fourth} cancels the third sum of~\eqref{eq:Vpsi-2-four}, and the two remaining halves combine into
\begin{equation}
\sum_{i=0}^{P} w_i \sum_{l=0}^{P} D_{il}\,\aver{\boldsymbol{\psi}^{\mathrm{SRF}}}\cdot\jump{J\boldsymbol{a}^{1}} = \sum_{i=0}^{P} w_i\,\boldsymbol{\psi}^{\mathrm{SRF}}_{i}\cdot\sum_{l=0}^{P} D_{il}\bigl(J\boldsymbol{a}^{1}\bigr)_{l}.
\label{eq:Vpsi-2}
\end{equation}
 This term vanishes by the discrete metric identities~\eqref{eq:metric-identities}.

With this term dropped, $\mathcal{V}_{\psi}$ reduces to the second term. Expanding the jump gives
\begin{equation}
\begin{split}
\mathcal{V}_{\psi} = -\sum_{i=0}^{P} w_i \sum_{l=0}^{P} D_{il}\,\jump{J\boldsymbol{a}^{1}\cdot\boldsymbol{\psi}^{\mathrm{SRF}}}
&= -\sum_{i=0}^{P} w_i \sum_{l=0}^{P} D_{il}\,\bigl(J\boldsymbol{a}^{1}\cdot\boldsymbol{\psi}^{\mathrm{SRF}}\bigr)_{l}
+ \sum_{i=0}^{P} w_i\,\bigl(J\boldsymbol{a}^{1}\cdot\boldsymbol{\psi}^{\mathrm{SRF}}\bigr)_{i}\sum_{l=0}^{P} D_{il} \\
&= -\sum_{l=0}^{P} \bigl(J\boldsymbol{a}^{1}\cdot\boldsymbol{\psi}^{\mathrm{SRF}}\bigr)_{l}\sum_{i=0}^{P} w_i D_{il}
= -\sum_{i=0}^{P} B_{ii}\,\bigl(J\boldsymbol{a}^{1}\bigr)_{i}\cdot\boldsymbol{\psi}^{\mathrm{SRF}}_{i},
\end{split}
\label{eq:V-psi}
\end{equation}
where the second sum of the first line vanishes by~\eqref{eq:D-constants}, the order of summation is exchanged in the remaining one, \eqref{eq:col-sums} is used, and the index is renamed $l\to i$. This term is nonzero only at $i=0$ and $i=P$ and so lies on the element boundary. When summed over all elements, these terms cancel against the interface terms, as shown in Section~\ref{subsec:entropy-stability}. This is the standard result for entropy-conserving split-form schemes in the inertial frame~\cite{gassnerWintersKopriva2016}.

\paragraph{Frame-velocity residual contribution.}
The residual contribution has no counterpart in the inertial frame and is the non-standard part of the analysis. In vector form the residual~\eqref{eq:residual-value} reads $\boldsymbol{r}=\aver{\rho}\jump{\boldsymbol{u}_\Omega}$. Substituting it into $\mathcal{V}_{r}$,
\begin{equation}
\mathcal{V}_{r} = - \sum_{i=0}^{P} w_i \sum_{l=0}^{P} D_{il}\,
\aver{\rho}\,\aver{J\boldsymbol{a}^{1}}\cdot\jump{\boldsymbol{u}_\Omega}
= -\mathcal{R}^{1},
\label{eq:vol-with-residual}
\end{equation}
where $\mathcal{R}^{1}$ is the residual contraction along the first reference direction. Together with its counterparts in the other two directions it defines
\begin{equation}
\mathcal{R} := \sum_{n=1}^{3}\mathcal{R}^{n},
\qquad
\mathcal{R}^{1} = \sum_{i,l} w_iD_{il}\,
\aver{\rho}\,\aver{J\boldsymbol{a}^{1}}\cdot\jump{\boldsymbol{u}_\Omega}.
\label{eq:R-def}
\end{equation}

The factor $\aver{J\boldsymbol{a}^{1}}\cdot\jump{\boldsymbol{u}_\Omega}$ changes sign when $i$ and $l$ are exchanged, because the average is symmetric and the jump antisymmetric, and it vanishes for $l=i$. Writing the average of the density as $\aver{\rho}=\tfrac12(\rho_i+\rho_l)$ splits $\mathcal{R}^{1}$ into two sums,
\begin{equation}
\mathcal{R}^{1}
= \tfrac12\sum_{i,l} w_iD_{il}\,\rho_{i}\,\aver{J\boldsymbol{a}^{1}}\cdot\jump{\boldsymbol{u}_\Omega}
+ \tfrac12\sum_{i,l} w_iD_{il}\,\rho_{l}\,\aver{J\boldsymbol{a}^{1}}\cdot\jump{\boldsymbol{u}_\Omega}.
\label{eq:rho-split}
\end{equation}
In the second sum the density is evaluated at node $l$. Exchanging the names of the summation indices, $i\leftrightarrow l$, moves it to node $i$ and changes the sign of the factor,
\begin{equation}
\tfrac12\sum_{i,l} w_iD_{il}\,\rho_{l}\,\aver{J\boldsymbol{a}^{1}}\cdot\jump{\boldsymbol{u}_\Omega}
= -\tfrac12\sum_{i,l} w_lD_{li}\,\rho_{i}\,\aver{J\boldsymbol{a}^{1}}\cdot\jump{\boldsymbol{u}_\Omega}.
\label{eq:rho-swap}
\end{equation}
The summation-by-parts property~\eqref{eq:deriv-sbp} in the form $w_lD_{li}=B_{il}-w_iD_{il}$ then gives
\begin{equation}
-\tfrac12\sum_{i,l} w_lD_{li}\,\rho_{i}\,\aver{J\boldsymbol{a}^{1}}\cdot\jump{\boldsymbol{u}_\Omega}
= -\tfrac12\sum_{i,l} B_{il}\,\rho_{i}\,\aver{J\boldsymbol{a}^{1}}\cdot\jump{\boldsymbol{u}_\Omega}
+ \tfrac12\sum_{i,l} w_iD_{il}\,\rho_{i}\,\aver{J\boldsymbol{a}^{1}}\cdot\jump{\boldsymbol{u}_\Omega}.
\label{eq:rho-relabel}
\end{equation}
Since $B$ is diagonal, only $l=i$ remains in the first sum on the right, and it vanishes because the factor is zero for $l=i$. The second sum of~\eqref{eq:rho-split} is therefore equal to the first, and
\begin{equation}
\mathcal{R}^{1} = \sum_{i,l} w_iD_{il}\,\rho_{i}\,\aver{J\boldsymbol{a}^{1}}\cdot\jump{\boldsymbol{u}_\Omega}
= \sum_{i=0}^{P} w_i\,\rho_{i}\,\mathcal{G}^{1}_{i},
\qquad
\mathcal{G}^{1}_{i} := \sum_{l=0}^{P} D_{il}\,\aver{J\boldsymbol{a}^{1}}\cdot\jump{\boldsymbol{u}_\Omega}.
\label{eq:rho-out}
\end{equation}
The density now appears at a single node, outside the sum over $l$. Restoring the spectator indices and their weights, and defining $\mathcal{G}^{2}$ and $\mathcal{G}^{3}$ in the same way with $D_{jl}$, $J\boldsymbol{a}^{2}$ and $D_{kl}$, $J\boldsymbol{a}^{3}$, the sum over the three directions is
\begin{equation}
\mathcal{R} = \sum_{i,j,k=0}^{P} w_iw_jw_k\,\rho_{ijk}
\bigl(\mathcal{G}^{1}_{ijk}+\mathcal{G}^{2}_{ijk}+\mathcal{G}^{3}_{ijk}\bigr),
\label{eq:nodal-condition}
\end{equation}
with
\begin{equation}
\mathcal{G}^{1}_{ijk} = \sum_{l=0}^{P} D_{il}\,
\aver{J\boldsymbol{a}^{1}}\cdot\jump{\boldsymbol{u}_\Omega}
\label{eq:G-def}
\end{equation}
evaluated between the nodes $(i,j,k)$ and $(l,j,k)$. The weights are positive and the nodal densities are values of the solution, hence arbitrary, so $\mathcal{R}=0$ for every state if and only if
\begin{equation}
\mathcal{G}^{1}_{ijk}+\mathcal{G}^{2}_{ijk}+\mathcal{G}^{3}_{ijk}=0
\label{eq:G-condition}
\end{equation}
at every node. This condition no longer involves the solution, only the derivative matrix, the metrics and the frame velocity. Section~\ref{subsubsec:residual-vanishing} shows that it is satisfied on straight-sided elements.

\subsubsection{Vanishing of the residual entropy condition on straight-sided elements}
\label{subsubsec:residual-vanishing}
On an element with straight edges the mapping $\boldsymbol{X}$ is trilinear, of degree one in each reference coordinate. The frame velocity $\boldsymbol{u}_\Omega=\boldsymbol{\omega}\times(\boldsymbol{X}-\boldsymbol{x}_0)$ is a linear function of $\boldsymbol{X}$ and is therefore trilinear as well. The covariant basis vectors $\boldsymbol{a}_2=\partial_{\xi^2}\boldsymbol{X}$ and $\boldsymbol{a}_3=\partial_{\xi^3}\boldsymbol{X}$ are each of degree one in $\xi^1$, so that $J\boldsymbol{a}^{1}=\boldsymbol{a}_2\times\boldsymbol{a}_3$ is of degree two in $\xi^1$, and $J\boldsymbol{a}^{1}\cdot\boldsymbol{u}_\Omega$ is of degree three in $\xi^1$. The spectator indices are again suppressed.

Writing out the average and the jump in the first contribution~\eqref{eq:G-def},
\begin{equation}
\begin{split}
\mathcal{G}^{1}_{i}
&= \tfrac12\sum_{l=0}^{P} D_{il}\,\bigl[(J\boldsymbol{a}^{1})_i+(J\boldsymbol{a}^{1})_l\bigr]\cdot\bigl[(\boldsymbol{u}_\Omega)_l-(\boldsymbol{u}_\Omega)_i\bigr] \\
&= \tfrac12(J\boldsymbol{a}^{1})_i\cdot\sum_{l=0}^{P} D_{il}(\boldsymbol{u}_\Omega)_l
- \tfrac12(J\boldsymbol{a}^{1})_i\cdot(\boldsymbol{u}_\Omega)_i\sum_{l=0}^{P} D_{il} \\
&\quad+ \tfrac12\sum_{l=0}^{P} D_{il}\bigl(J\boldsymbol{a}^{1}\cdot\boldsymbol{u}_\Omega\bigr)_l
- \tfrac12(\boldsymbol{u}_\Omega)_i\cdot\sum_{l=0}^{P} D_{il}(J\boldsymbol{a}^{1})_l .
\end{split}
\label{eq:G-expand}
\end{equation}
The second term vanishes by the zero row sums~\eqref{eq:D-constants}, and the remaining three are nodal derivatives,
\begin{equation}
\mathcal{G}^{1}_{i}
= \tfrac12(J\boldsymbol{a}^{1})_i\cdot\sum_{l=0}^{P} D_{il}(\boldsymbol{u}_\Omega)_l
+ \tfrac12\sum_{l=0}^{P} D_{il}\bigl(J\boldsymbol{a}^{1}\cdot\boldsymbol{u}_\Omega\bigr)_l
- \tfrac12(\boldsymbol{u}_\Omega)_i\cdot\sum_{l=0}^{P} D_{il}(J\boldsymbol{a}^{1})_l .
\label{eq:G-affine}
\end{equation}
The Gauss--Lobatto derivative matrix differentiates polynomials of degree at most $P$ exactly. For $P\geq3$ the three derivatives in~\eqref{eq:G-affine} are therefore exact, and the product rule holds at the nodes, $\sum_{l} D_{il}(J\boldsymbol{a}^{1}\cdot\boldsymbol{u}_\Omega)_l=(J\boldsymbol{a}^{1})_i\cdot\sum_{l} D_{il}(\boldsymbol{u}_\Omega)_l+(\boldsymbol{u}_\Omega)_i\cdot\sum_{l} D_{il}(J\boldsymbol{a}^{1})_l$. Substituting it into the second term of~\eqref{eq:G-affine}, the terms with the derivative of the metrics cancel and
\begin{equation}
\mathcal{G}^{1}_{i} = (J\boldsymbol{a}^{1})_i\cdot\sum_{l=0}^{P} D_{il}(\boldsymbol{u}_\Omega)_l .
\label{eq:G-exact}
\end{equation}
Since $\boldsymbol{u}_\Omega$ is a linear function of $\boldsymbol{X}$ and is differentiated exactly, $\sum_{l} D_{il}(\boldsymbol{u}_\Omega)_l=(\partial_{\xi^1}\boldsymbol{u}_\Omega)_i=\boldsymbol{\omega}\times(\boldsymbol{a}_1)_i$. Writing the result as a scalar triple product,
\begin{equation}
\mathcal{G}^{1}_{i}
= \bigl(J\boldsymbol{a}^{1}\cdot(\boldsymbol{\omega}\times\boldsymbol{a}_1)\bigr)_i
= \boldsymbol{\omega}\cdot\bigl(\boldsymbol{a}_1\times J\boldsymbol{a}^{1}\bigr)_i,
\label{eq:G-triple}
\end{equation}
and correspondingly in the other two directions.

Restoring the spectator indices, adding the three directions, and using $J\boldsymbol{a}^{1}=\boldsymbol{a}_2\times\boldsymbol{a}_3$ with its cyclic counterparts,
\begin{equation}
\mathcal{G}^{1}_{ijk}+\mathcal{G}^{2}_{ijk}+\mathcal{G}^{3}_{ijk}
= \boldsymbol{\omega}\cdot\sum_{n=1}^{3}\boldsymbol{a}_n\times J\boldsymbol{a}^{n}
= \boldsymbol{\omega}\cdot\Bigl[
   \boldsymbol{a}_1\times(\boldsymbol{a}_2\times\boldsymbol{a}_3)
 + \boldsymbol{a}_2\times(\boldsymbol{a}_3\times\boldsymbol{a}_1)
 + \boldsymbol{a}_3\times(\boldsymbol{a}_1\times\boldsymbol{a}_2)\Bigr] = 0
\label{eq:jacobi}
\end{equation}
by the Jacobi identity. The three cross products do not vanish individually, but their cyclic sum does.

Hence $\mathcal{R}=0$ by~\eqref{eq:nodal-condition}. Sections~\ref{subsec:frame-residual} and~\ref{subsubsec:residual-vanishing} thus establish the following result.

\begin{lemma}[Entropy neutrality of the frame-velocity residual]
\label{lem:residual-neutral}
On a straight-sided hexahedral element with $P\geq3$, the residual contraction $\mathcal{R}$ in~\eqref{eq:R-def} vanishes for every state. The frame-velocity residual~\eqref{eq:pairwise-residual}, although in general nonzero for pairs of nodes in the element, therefore makes no net contribution to the entropy balance of the split-form volume term.
\end{lemma}

This covers the Cartesian meshes. On curved elements however the mapping is of higher degree, and the product $J\boldsymbol{a}^{n}\cdot\boldsymbol{u}_\Omega$ exceeds the polynomial degree of the approximation, so the derivative matrix no longer differentiates it exactly and the product rule used in~\eqref{eq:G-exact} fails.
% Establishing the result there requires a discrete counterpart of $\nabla\cdot\boldsymbol{u}_\Omega=0$ that survives this aliasing, and remains open.

\subsection{Semi-discrete entropy stability}
\label{subsec:entropy-stability}
We now combine the results of this section into a semi-discrete entropy statement, accounting for the inviscid fluxes, the viscous fluxes and the Coriolis source term. We assume periodic boundary conditions and ignore all boundary contributions. 

\begin{theorem}[Semi-discrete entropy stability]
\label{thm:semidiscrete-entropy}
On a periodic, conforming mesh of straight-sided hexahedral elements with $P\geq3$, the semi-discrete scheme~\eqref{eq:discrete-weak-form-SRF} with the entropy-conserving flux~\eqref{eq:entropy-flux-SRF} at the interfaces and in the split-form volume term~\eqref{eq:split-volume}, and with the BR1 viscous discretization, satisfies
\begin{equation}
\frac{d}{dt} \sum_{e=1}^{K} \langle J \eta(\boldsymbol{q}), 1 \rangle_{E,P} = -\mathcal{D}^{\mathrm{v}}_h \leq 0,
\label{eq:semidiscrete-entropy-inequality}
\end{equation}
where $\mathcal{D}^{\mathrm{v}}_h \geq 0$ is the discrete viscous dissipation. In the inviscid case, $\mathcal{D}^{\mathrm{v}}_h=0$ and the total entropy is conserved.
\end{theorem}

\begin{proof}
We set the test function in the first equation of~\eqref{eq:discrete-weak-form-SRF} to the discrete entropy variables, $\boldsymbol{\phi}_q=\boldsymbol{w}$, and sum over all elements. The terms are treated in turn.

\emph{Time derivative.} Since the quadrature is collocated at the solution nodes, and $\boldsymbol{w}^{\top}\partial_t\boldsymbol{q}=\partial_t\eta$ at each node by the chain rule and~\eqref{eq:entropy-variables},
\begin{equation}
\langle J\partial_t\boldsymbol{q},\boldsymbol{w}\rangle_{E,P}
= \sum_{i,j,k=0}^{P} w_iw_jw_k\,J_{ijk}\,\boldsymbol{w}^{\top}_{ijk}\,\partial_t\boldsymbol{q}_{ijk}
= \frac{d}{dt}\langle J\eta(\boldsymbol{q}),1\rangle_{E,P}.
\label{eq:stab-time}
\end{equation}

\emph{Inviscid terms.} With $\boldsymbol{\phi}_q=\boldsymbol{w}$, the inviscid terms of~\eqref{eq:discrete-weak-form-SRF} on an element $e$ are the surface and volume terms
\begin{equation}
\mathcal{I}_e = \int\limits_{\partial E,P} \boldsymbol{w}^{\top}\bigl(\mathcal{M}_5^{\top}\boldsymbol{F}^{\mathrm{SRF},*}\bigr)\cdot\hat{\boldsymbol{n}}\,dS_\xi
- \left\langle \mathcal{M}_5^{\top}\boldsymbol{F}^{\mathrm{SRF}},\nabla_\xi\boldsymbol{w}\right\rangle_{E,P},
\label{eq:stab-inv-def}
\end{equation}
where the volume term is discretized in the split form~\eqref{eq:split-volume}. Along the first reference direction, on the line of nodes with fixed spectator indices $j,k$, the volume term is the quantity $\mathcal{V}$ of~\eqref{eq:V-start}, which we denote $\mathcal{V}^{1}_{jk}$. Restoring the spectator weights and adding the analogous quantities of the other two directions,
\begin{equation}
- \left\langle \mathcal{M}_5^{\top}\boldsymbol{F}^{\mathrm{SRF}},\nabla_\xi\boldsymbol{w}\right\rangle_{E,P}
= \sum_{j,k=0}^{P} w_jw_k\,\mathcal{V}^{1}_{jk}
+ \sum_{i,k=0}^{P} w_iw_k\,\mathcal{V}^{2}_{ik}
+ \sum_{i,j=0}^{P} w_iw_j\,\mathcal{V}^{3}_{ij}.
\label{eq:stab-vol-sum}
\end{equation}
By~\eqref{eq:V-jump}--\eqref{eq:V-parts}, each $\mathcal{V}^{n}$ is the sum $\mathcal{V}^{n}_{\psi}+\mathcal{V}^{n}_{r}$ of an entropy-potential and a residual contribution. By~\eqref{eq:vol-with-residual}, the residual contributions of the three directions add up to $-\mathcal{R}$, which vanishes by Lemma~\ref{lem:residual-neutral}. The entropy-potential contribution along the first direction consists of the metric term~\eqref{eq:Vpsi-2} and the boundary term~\eqref{eq:V-psi},
\begin{equation}
\mathcal{V}^{1}_{\psi} = \sum_{i=0}^{P} w_i\,\boldsymbol{\psi}^{\mathrm{SRF}}_{i}\cdot\sum_{l=0}^{P} D_{il}\bigl(J\boldsymbol{a}^{1}\bigr)_{l}
- \sum_{i=0}^{P} B_{ii}\,\bigl(J\boldsymbol{a}^{1}\cdot\boldsymbol{\psi}^{\mathrm{SRF}}\bigr)_{i},
\label{eq:stab-vpsi}
\end{equation}
and correspondingly in the other two directions. With the spectator weights restored, the metric terms of the three directions add up to
\begin{equation}
\sum_{i,j,k=0}^{P} w_iw_jw_k\,\boldsymbol{\psi}^{\mathrm{SRF}}_{ijk}\cdot
\Bigl[\sum_{l=0}^{P} D_{il}\bigl(J\boldsymbol{a}^{1}\bigr)_{ljk}
+\sum_{l=0}^{P} D_{jl}\bigl(J\boldsymbol{a}^{2}\bigr)_{ilk}
+\sum_{l=0}^{P} D_{kl}\bigl(J\boldsymbol{a}^{3}\bigr)_{ijl}\Bigr] = 0,
\label{eq:stab-metric}
\end{equation}
by the discrete metric identities~\eqref{eq:metric-identities}. Since $B=\mathrm{diag}(-1,0,\dots,0,1)$, the boundary terms with the weights $w_jw_k$ form the Gauss--Lobatto quadrature over the faces $\xi^1=\pm1$,
\begin{equation}
\sum_{j,k=0}^{P} w_jw_k\sum_{i=0}^{P} B_{ii}\bigl(J\boldsymbol{a}^{1}\cdot\boldsymbol{\psi}^{\mathrm{SRF}}\bigr)_{ijk}
= \int\limits_{\xi^1=\pm1,\,P}\bigl(\mathcal{M}^{\top}\boldsymbol{\psi}^{\mathrm{SRF}}\bigr)\cdot\hat{\boldsymbol{n}}\,dS_\xi ,
\label{eq:stab-face1}
\end{equation}
with $\mathcal{M}^{\top}\boldsymbol{\psi}^{\mathrm{SRF}}=(J\boldsymbol{a}^{1}\cdot\boldsymbol{\psi}^{\mathrm{SRF}},\,J\boldsymbol{a}^{2}\cdot\boldsymbol{\psi}^{\mathrm{SRF}},\,J\boldsymbol{a}^{3}\cdot\boldsymbol{\psi}^{\mathrm{SRF}})^{\top}$ and the outward reference normal $\hat{\boldsymbol{n}}=\pm\boldsymbol{e}_1$. The other two directions give the remaining faces. With these results and $\mathcal{R}=0$, \eqref{eq:stab-inv-def} becomes
\begin{equation}
\mathcal{I}_e = \int\limits_{\partial E,P}\Bigl[\boldsymbol{w}^{\top}\bigl(\mathcal{M}_5^{\top}\boldsymbol{F}^{\mathrm{SRF},*}\bigr)-\mathcal{M}^{\top}\boldsymbol{\psi}^{\mathrm{SRF}}\Bigr]\cdot\hat{\boldsymbol{n}}\,dS_\xi
= \sum_{f\subset\partial e}\int_{f,P}\bigl(\boldsymbol{w}^{\top}\boldsymbol{F}^{\mathrm{SRF},*}-\boldsymbol{\psi}^{\mathrm{SRF}}\bigr)\cdot\boldsymbol{n}\,\hat{J}_f\,dS_\xi ,
\label{eq:stab-element-boundary}
\end{equation}
with $\boldsymbol{n}$ the outward physical unit normal and $\hat{J}_f$ the surface Jacobian of face $f$.

Summing over all elements, each face is shared by two elements $L$ and $R$, which share the face nodes, the surface Jacobian and the numerical flux, and have opposite outward normals $\pm\boldsymbol{n}$. Their contributions at each face node add up to
\begin{equation}
\bigl(\boldsymbol{w}_L^{\top}\boldsymbol{F}^{\mathrm{SRF},*}-\boldsymbol{\psi}^{\mathrm{SRF}}_L\bigr)\cdot\boldsymbol{n}
-\bigl(\boldsymbol{w}_R^{\top}\boldsymbol{F}^{\mathrm{SRF},*}-\boldsymbol{\psi}^{\mathrm{SRF}}_R\bigr)\cdot\boldsymbol{n}
= -\Bigl(\jump{\boldsymbol{w}}^{\top}\boldsymbol{F}^{\mathrm{SRF},*}-\jump{\boldsymbol{\psi}^{\mathrm{SRF}}}\Bigr)\cdot\boldsymbol{n} = 0,
\label{eq:stab-interior-face}
\end{equation}
by the definition~\eqref{eq:entropy-conservation-condition} of the entropy-conserving flux, which holds at interfaces since $\jump{\boldsymbol{u}_\Omega}=0$ there. With periodic boundary conditions every face is shared, so that
\begin{equation}
\sum_{e=1}^{K}\mathcal{I}_e = 0 .
\label{eq:stab-inv-zero}
\end{equation}

\emph{Viscous terms.} The BR1 discretization with the traces~\eqref{eq:BR1-traces} contributes, after summation over the elements of the periodic mesh~\cite{gassnerBR12018},
\begin{equation}
-\mathcal{D}^{\mathrm{v}}_h, \qquad \mathcal{D}^{\mathrm{v}}_h\geq0,
\label{eq:stab-viscous}
\end{equation}
where $\mathcal{D}^{\mathrm{v}}_h$ is the discrete counterpart of the dissipation $\mathcal{D}^{\mathrm{v}}$ in~\eqref{eq:viscous-splitting}.

\emph{Coriolis source.} The source term is evaluated at the nodes, where the momentum component of $\boldsymbol{w}$ is $\rho\boldsymbol{u}/p$, so that by the orthogonality of $\boldsymbol{u}$ and $\boldsymbol{\omega}\times\boldsymbol{u}$ at each node,
\begin{equation}
\langle J\boldsymbol{w}^{\top}\boldsymbol{s}^{\mathrm{SRF}},1\rangle_{E,P}
= -\sum_{i,j,k=0}^{P} w_iw_jw_k\,J_{ijk}\,\frac{\rho_{ijk}^2}{p_{ijk}}\,\boldsymbol{u}_{ijk}\cdot(\boldsymbol{\omega}\times\boldsymbol{u}_{ijk}) = 0 .
\label{eq:discrete-coriolis-neutral}
\end{equation}
The Coriolis source term is therefore entropy neutral in the discrete formulation, as in the continuous case of Lemma~\ref{lem:coriolis-neutral}.

\emph{Combination.} Summing~\eqref{eq:stab-time}, \eqref{eq:stab-inv-zero}, \eqref{eq:stab-viscous} and~\eqref{eq:discrete-coriolis-neutral} over all elements,
\begin{equation}
\frac{d}{dt} \sum_{e=1}^{K} \langle J \eta(\boldsymbol{q}), 1 \rangle_{E,P} = -\mathcal{D}^{\mathrm{v}}_h \leq 0,
\label{eq:discrete-entropy-balance-monitor}
\end{equation}
which is~\eqref{eq:semidiscrete-entropy-inequality}.
\end{proof}
If a dissipative flux, such as the Lax--Friedrichs or Roe flux, is used at the interfaces instead of the entropy-conserving flux, the interface terms add a non-positive contribution to the right-hand side, and the equality in~\eqref{eq:semidiscrete-entropy-inequality} becomes an inequality.

\section{Numerical experiments}
\label{sec:numerical-experiments}
We now verify the theoretical results of Sections~\ref{sec:continuous-entropy}--\ref{sec:discrete-entropy}. Unless otherwise stated, all computations use the split-form DGSEM with the entropy-conserving flux~\eqref{eq:entropy-flux-SRF} in the volume, a Roe flux at the interfaces, and the BR1 scheme for the viscous terms. Time integration is performed with an explicit low-storage third-order Runge--Kutta scheme. A purely entropy-conserving scheme, with the entropy-conserving flux also at the interfaces, is known to be oscillatory~\cite{chandrashekar2013,winters2018comparative}, as also shown below. We refer to this variant as the central scheme. Pairing the entropy-conserving volume discretization with a dissipative interface flux, Roe or Lax--Friedrichs, adds a small amount of interface dissipation and gives the entropy-stable scheme used in most of the experiments. The experiments that follow are designed to demonstrate the robustness of the entropy-stable scheme, its accuracy, and, through a comparison with an established commercial solver, the validity of the implementation and its applicability to a practical rotating-machinery configuration. The implementation was developed within HORSES3D-GPU~\cite{ntoukas2026horses3dgpu}, which runs on both CPUs and GPUs. The source code is publicly available at \url{https://github.com/horses-framework/horses3d-gpu}.

\subsection{Robustness: Taylor--Green vortex}
\label{subsec:robustness-case}
To highlight the practical value of the entropy-stable formulation, we consider an under-resolved configuration in which the standard DGSEM, with the volume term in its original, non-split form, diverges while the entropy-stable split-form scheme remains robust. In line with the behavior reported for under-resolved turbulent computations with split-form dealiased DG schemes~\cite{winters2018comparative}, we consider an under-resolved, inviscid Taylor--Green vortex, here with rotation. The inviscid setting is deliberately challenging, as it provides no stabilizing viscous dissipation. The initial conditions are given by
\begin{equation}
\begin{aligned}
\rho &= \rho_0, \\
u &= u_0 \sin(x/L_0)\cos(y/L_0)\cos(z/L_0), \\
v &= -u_0 \cos(x/L_0)\sin(y/L_0)\cos(z/L_0), \\
w &= 0,
\end{aligned}
\end{equation}
with the corresponding pressure field:
\begin{equation}
p =
\frac{\rho_0 u_0^2}{\gamma M_0^2}
+
\frac{\rho_0 u_0^2}{16}
\left[
\left(
\cos(2x/L_0)+\cos(2y/L_0)
\right)
\left(
\cos(2z/L_0)+2
\right)
\right].
\end{equation}
\begin{figure}[htbp]
\centering
\includegraphics[width=0.7\linewidth]{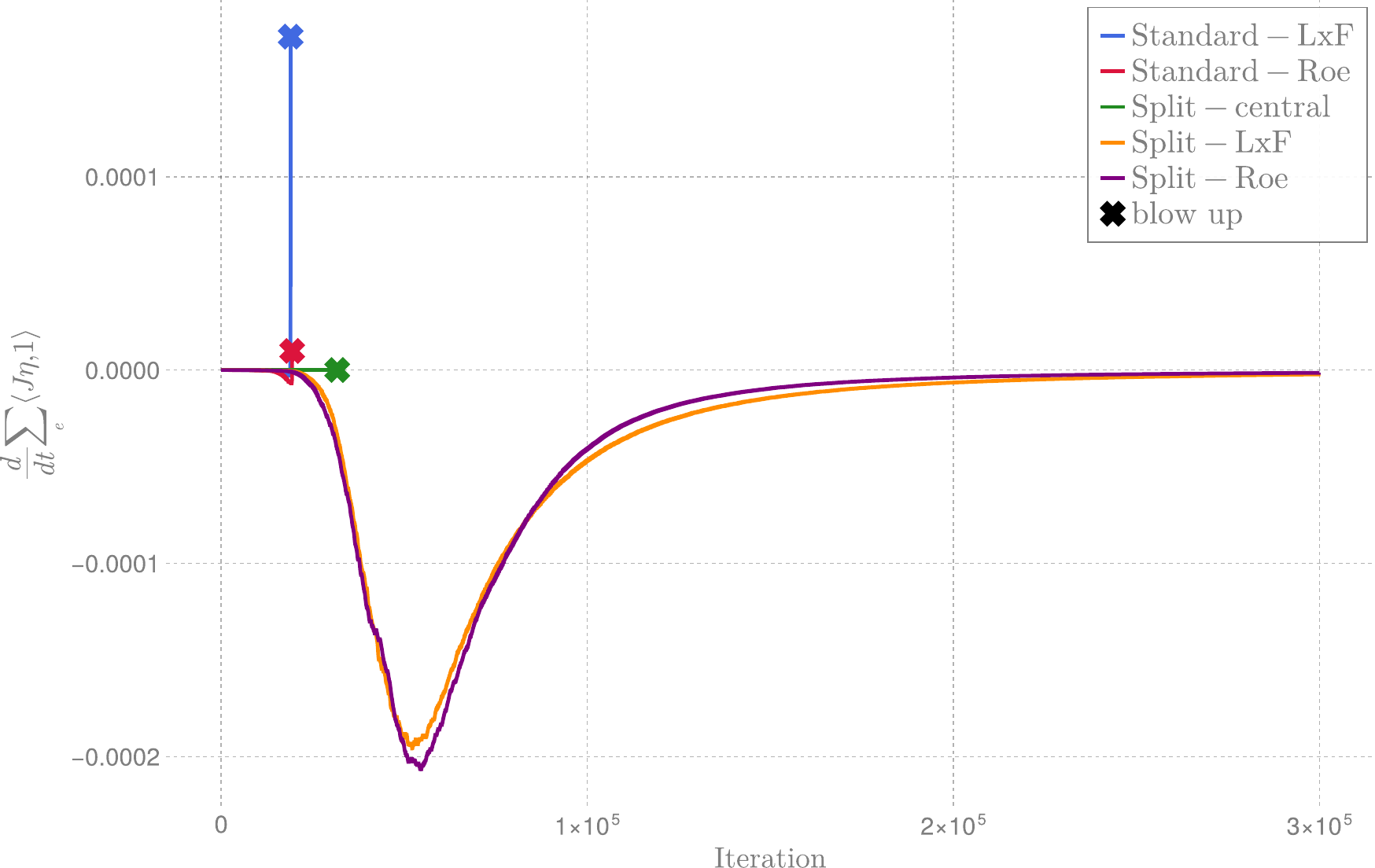}
\caption{Discrete entropy balance, the left-hand side of~\eqref{eq:discrete-entropy-balance-monitor}, versus iteration count for the rotating Taylor--Green vortex. The entropy-stable split-form DGSEM remains stable while the others crash. The entropy-conserving split-form DGSEM maintains a machine zero entropy balance but still diverges.}
\label{fig:entropy_balance}
\end{figure}

The parameters are $\gamma=1.4$, $M_0=0.1$, $\rho_0=1$, $u_0=1$, and $L_0=1$, on a domain spanning $[0,2\pi]^3$ with periodic boundary conditions. We emphasize that periodic boundary conditions are not physical here, since the frame velocity $\boldsymbol{u}_\Omega$ is not periodic across opposite faces. The case is intended solely to demonstrate robustness. The rotation vector is $\boldsymbol{\omega} = (0,0,1)$, with the axis passing through the center of the domain. The domain is discretized with $N_e=14^3$ elements at polynomial order $P=8$, a resolution that is under-resolved and, as reported by \textcite{winters2018comparative} for the non-rotating case, causes the standard scheme to crash. We compare the standard DGSEM volume discretization, paired with Lax--Friedrichs and Roe interface fluxes, against the split-form discretization of the previous section, using central, Lax--Friedrichs, and Roe interface fluxes. A conservative CFL number of $0.25$ is used for all schemes. The mesh is Cartesian and $P\geq3$, so Theorem~\ref{thm:semidiscrete-entropy} applies.

Figure~\ref{fig:entropy_balance} reports the discrete entropy balance for the rotating Taylor--Green vortex, that is, the time derivative of the total discrete entropy, the left-hand side of~\eqref{eq:discrete-entropy-balance-monitor}. The standard DGSEM exhibits a growth in the entropy balance before diverging, whereas the entropy-stable split-form DGSEM remains stable. The purely entropy-conserving split-form scheme also diverges, but its entropy balance remains at machine zero throughout, up to the point of blow-up.  This demonstrates that (a) the Coriolis source term is entropy-neutral in the discrete setting, and (b) the split-form DGSEM preserves the discrete entropy balance in the presence of rotation.

That the central scheme satisfies the entropy identity to machine precision and nonetheless blows up is not a contradiction. Entropy conservation is an equality for the mathematical entropy $\eta$ and constrains neither positivity of density and pressure nor the growth of oscillations. Interface dissipation improves robustness without providing a positivity guarantee either.

\subsection{Accuracy: Isentropic vortex in a rotating frame}
\label{subsec:isentropic-vortex}
Having demonstrated robustness in the under-resolved case, we now turn to assess accuracy, since robustness does not by itself imply accuracy. We consider the isentropic vortex in a rotating frame, which we use both to quantify accuracy through an $hp$-convergence study and to confirm that the discrete entropy balance is maintained in the presence of rotation. The isentropic vortex is a smooth, inviscid flow with a closed-form exact solution. Since the inertial-frame solution is steady, the solution in the rotating frame is known exactly. Additionally, any spurious entropy production by the discrete Coriolis source would appear in the entropy balance. We prescribe the vortex without a background velocity field.

The radial distance is $r = \sqrt{(x - x_0)^2 + (y - y_0)^2}$ and the initial condition can be expressed in terms of the following functions:
\begin{subequations}
\begin{align}
T    &= 1 - \frac{(\gamma - 1)\beta_v^2}{8\gamma\pi^2} \exp(1 - r^2) \\
\rho &= T^{\frac{1}{\gamma - 1}} \\
p    &= \rho^\gamma \\
u    &= -\frac{\beta_v (y - y_0)}{2\pi} \exp\left(\frac{1 - r^2}{2}\right) \\
v    &= \frac{\beta_v (x - x_0)}{2\pi} \exp\left(\frac{1 - r^2}{2}\right) \\
w    &= 0
\end{align}
\end{subequations}
\begin{figure}[htbp]
    \centering
    \begin{subfigure}[b]{0.40\textwidth}
        \centering
        \includegraphics[width=\textwidth]{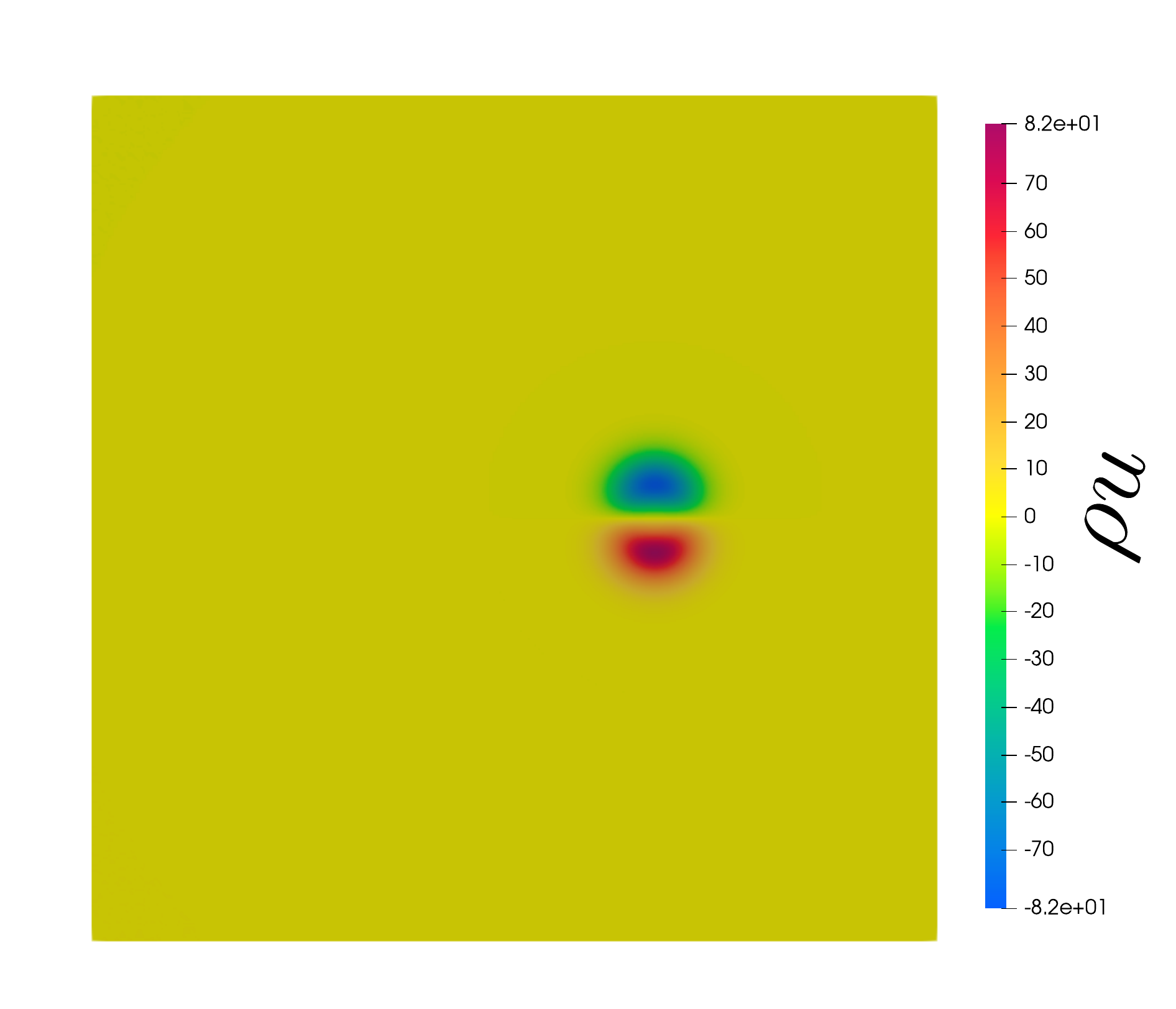}
        \caption{Initial condition, $t=0$.}
        \label{fig:IVh48P6t0}
    \end{subfigure}
    \hfill
    \begin{subfigure}[b]{0.40\textwidth}
        \centering
        \includegraphics[width=\textwidth]{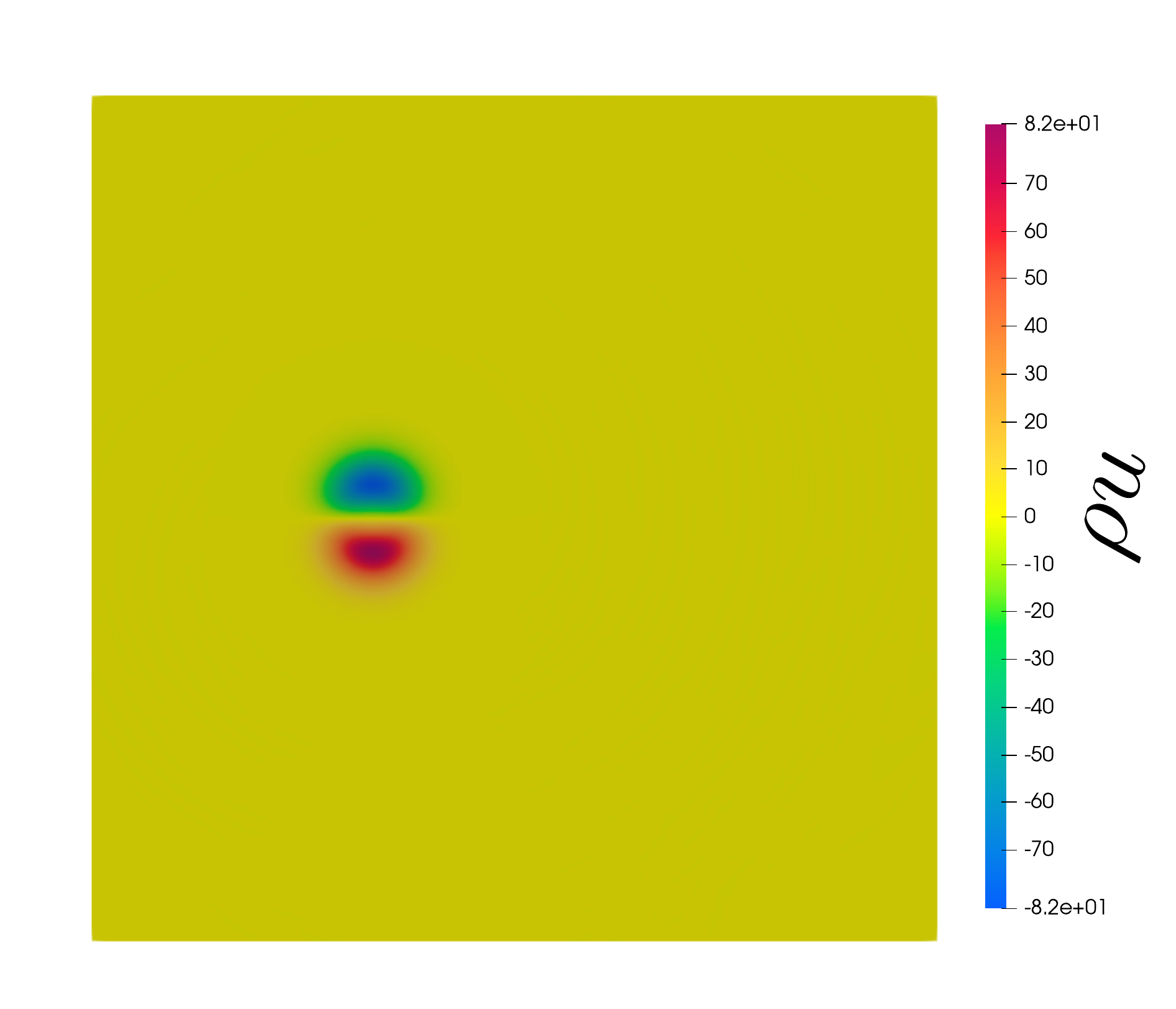}
        \caption{After $1.5$ revolutions.}
        \label{fig:IVh48P6t1.5rev}
    \end{subfigure}
    \caption{Momentum field $\rho u$ for the isentropic vortex in a rotating frame, computed with the split-form DGSEM and a Roe interface flux on a $48\times48$ mesh at polynomial order $P=6$.}
    \label{fig:IVparaview}
\end{figure}

The domain spans $[-15,15]^2$ in the plane, with a single element in the third direction and periodic boundary conditions everywhere to mimic a two-dimensional configuration. The mesh is Cartesian, so Theorem~\ref{thm:semidiscrete-entropy} applies for $P\geq3$. We place the boundaries far from the vortex core so that their influence is negligible. We take the center to be at $(x_0, y_0) = (5.0, 0.0)$, $\beta_v = 5.0$, and $\gamma = 1.4$. Whereas the vortex is canonically advected by a uniform background velocity, here it is instead carried by the rotation of the frame, at $10$ revolutions per unit time, i.e.\ $\boldsymbol{\omega} = (0,0,10\times 2\pi)$, about an axis through the origin. Because the inertial-frame vortex is a steady solution, the exact solution in the rotating frame at any time is the initial condition rigidly rotated backwards about the rotation axis. The simulation is run for three complete revolutions, and Figure~\ref{fig:IVparaview} shows the initial $\rho u$ field and the solution after $1.5$ revolutions.

\begin{table}[htbp]
\centering
\footnotesize
\begin{tabular}{c rr rr rr rr}
\toprule
Mesh & \multicolumn{2}{c}{$P=3$} & \multicolumn{2}{c}{$P=4$} & \multicolumn{2}{c}{$P=5$} & \multicolumn{2}{c}{$P=6$} \\
\cmidrule(lr){2-3}\cmidrule(lr){4-5}\cmidrule(lr){6-7}\cmidrule(lr){8-9}
 & $L_2$ error & EOC & $L_2$ error & EOC & $L_2$ error & EOC & $L_2$ error & EOC \\
\midrule
\multicolumn{9}{l}{\emph{Central}} \\
$40^2$ & \num{8.33e-02} & -- & \num{4.74e-02} & -- & \num{1.36e-03} & -- & \num{6.63e-04} & -- \\
$48^2$ & \num{3.07e-02} & 5.5 & \num{3.49e-02} & 1.7 & \num{3.69e-04} & 7.2 & \num{4.63e-04} & 2.0 \\
$56^2$ & \num{1.52e-02} & 4.6 & \num{1.75e-02} & 4.5 & \num{1.31e-04} & 6.7 & \num{1.76e-04} & 6.3 \\
$64^2$ & \num{9.86e-03} & 3.2 & \num{7.33e-03} & 6.5 & \num{6.52e-05} & 5.2 & \num{7.16e-05} & 6.7 \\
\midrule
\multicolumn{9}{l}{\emph{Roe}} \\
$40^2$ & \num{5.23e-02} & -- & \num{3.53e-03} & -- & \num{2.91e-04} & -- & \num{2.64e-05} & -- \\
$48^2$ & \num{2.22e-02} & 4.7 & \num{1.13e-03} & 6.2 & \num{8.52e-05} & 6.7 & \num{8.10e-06} & 6.5 \\
$56^2$ & \num{1.02e-02} & 5.0 & \num{4.40e-04} & 6.1 & \num{3.58e-05} & 5.6 & \num{2.70e-06} & 7.1 \\
$64^2$ & \num{4.98e-03} & 5.4 & \num{2.17e-04} & 5.3 & \num{1.54e-05} & 6.3 & \num{1.15e-06} & 6.4 \\
\bottomrule
\end{tabular}
\caption{$L_2$ error in $\rho E$ and experimental order of convergence (EOC) under mesh refinement for the isentropic vortex in a rotating frame, for the central and the Roe interface flux.}
\label{tab:eoc}
\end{table}

\begin{figure}[htbp]
\centering
\includegraphics[width=0.65\linewidth]{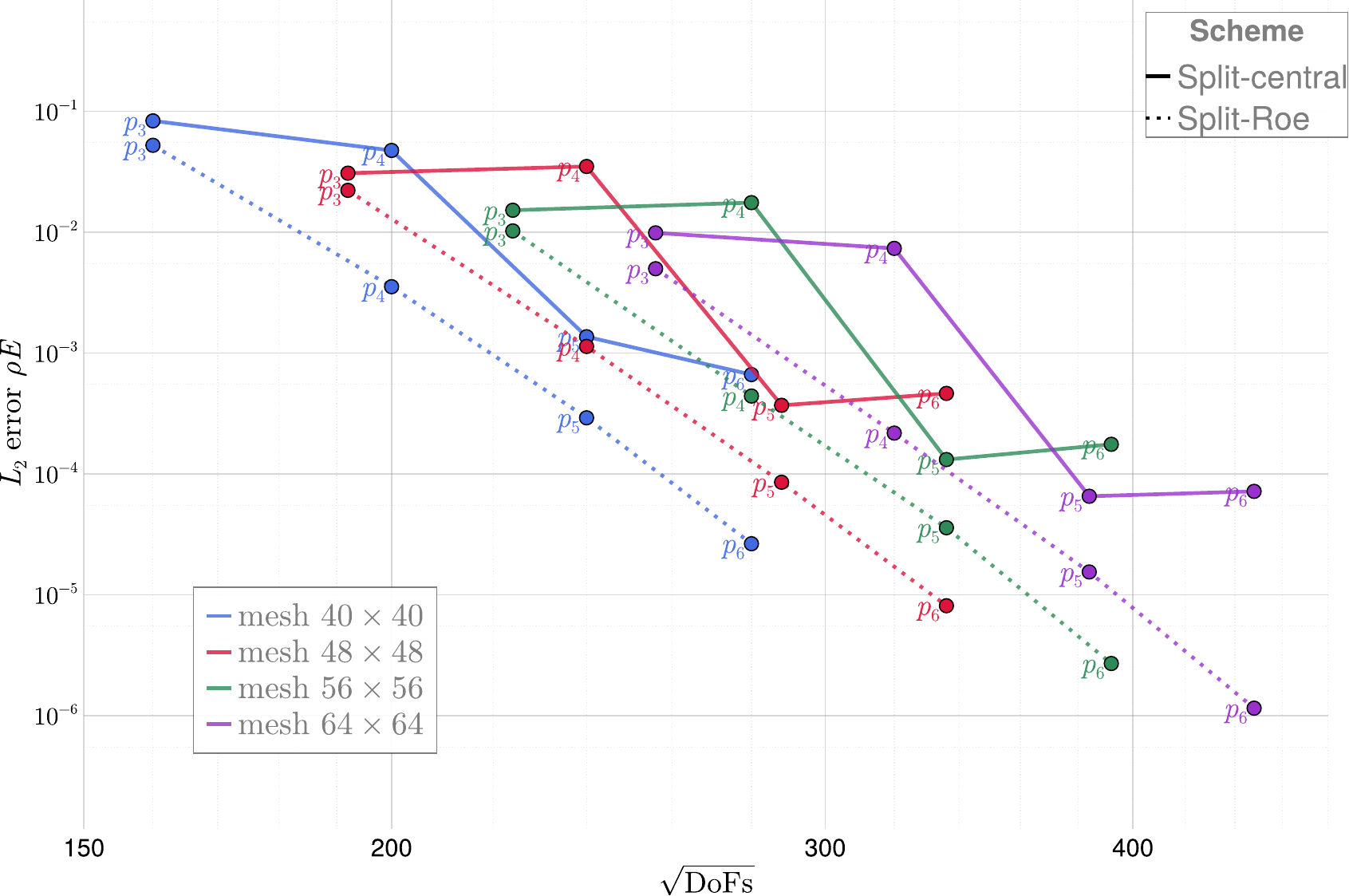}
\caption{$hp$-convergence of the $L_2$ error in the total energy $\rho E$ for the isentropic vortex in a rotating frame for an entropy-conserving and an entropy-stable scheme.}
\label{fig:convergence_plot}
\end{figure}

The $hp$-convergence study is carried out by varying both the number of elements and the polynomial order, and the $L_2$ error in the total energy $\rho E$ is obtained by comparing the numerical solution against the exact rotated solution. The errors in density and momentum exhibit similar behaviour but are omitted for brevity, as are the Lax--Friedrichs results, which mirror those of the Roe flux. Table~\ref{tab:eoc} lists the errors and the experimental orders of convergence under mesh refinement. On the finest meshes the purely entropy-conserving (central) scheme converges at about the rate $P$ for odd and $P+1$ for even polynomial orders, which is the odd/even effect of symmetric interface fluxes~\cite{gassnerWintersKopriva2016}, while on the coarsest meshes the even orders are still pre-asymptotic. The entropy-stable scheme with a Roe interface flux converges at rates close to or above $P+1$. Figure~\ref{fig:convergence_plot} shows the same errors against the number of degrees of freedom. The central scheme converges non-monotonically in the polynomial order, as a consequence of the odd/even effect, while the Roe scheme shows spectral convergence in the polynomial order and algebraic convergence under mesh refinement.

\begin{figure}[htbp]
    \centering
    \begin{subfigure}[b]{0.47\textwidth}
        \centering
        \includegraphics[width=\textwidth]{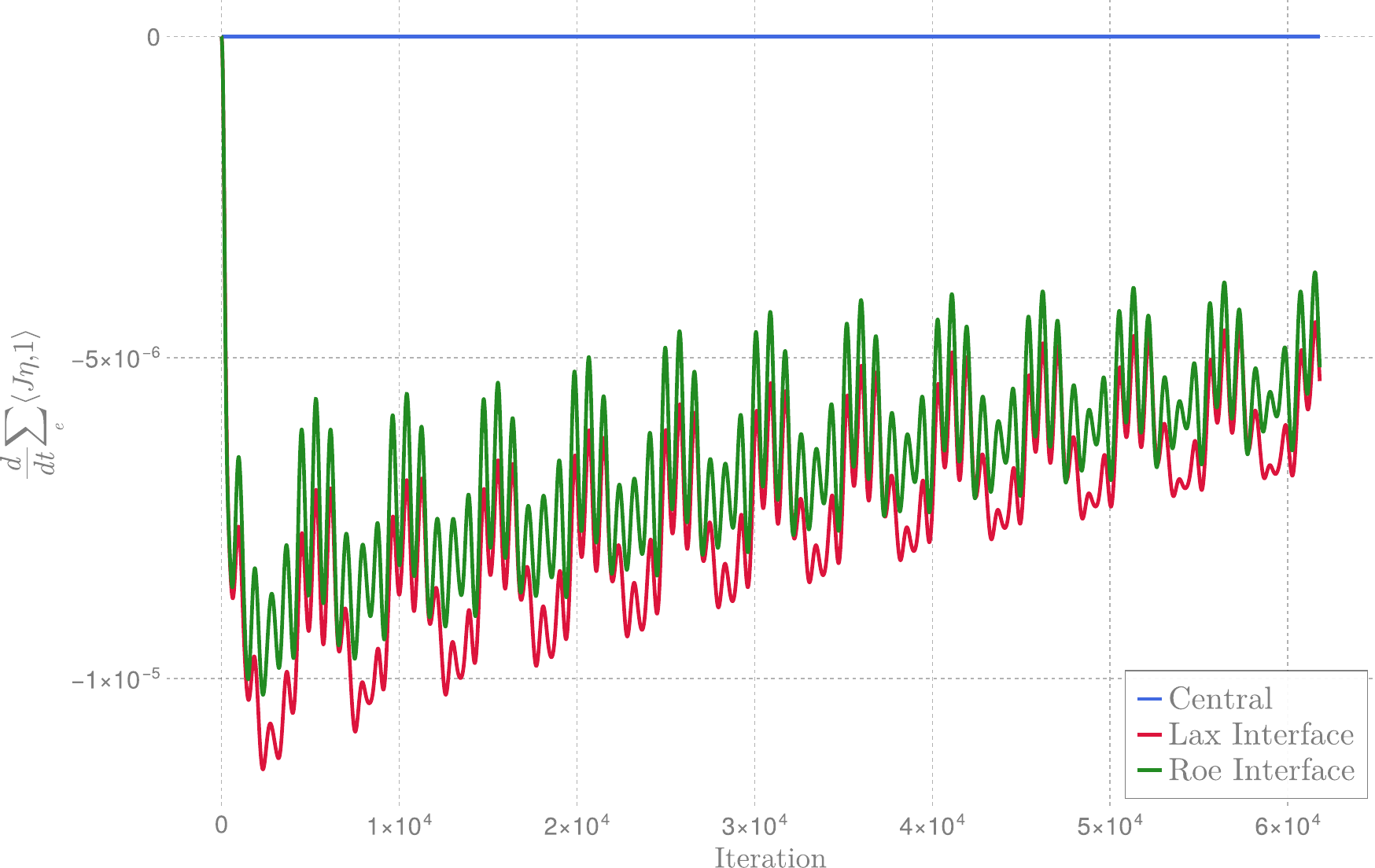}
        \caption{$24\times24$ elements, $P=3$.}
        \label{fig:IVh24P3}
    \end{subfigure}
    \hfill
    \begin{subfigure}[b]{0.47\textwidth}
        \centering
        \includegraphics[width=\textwidth]{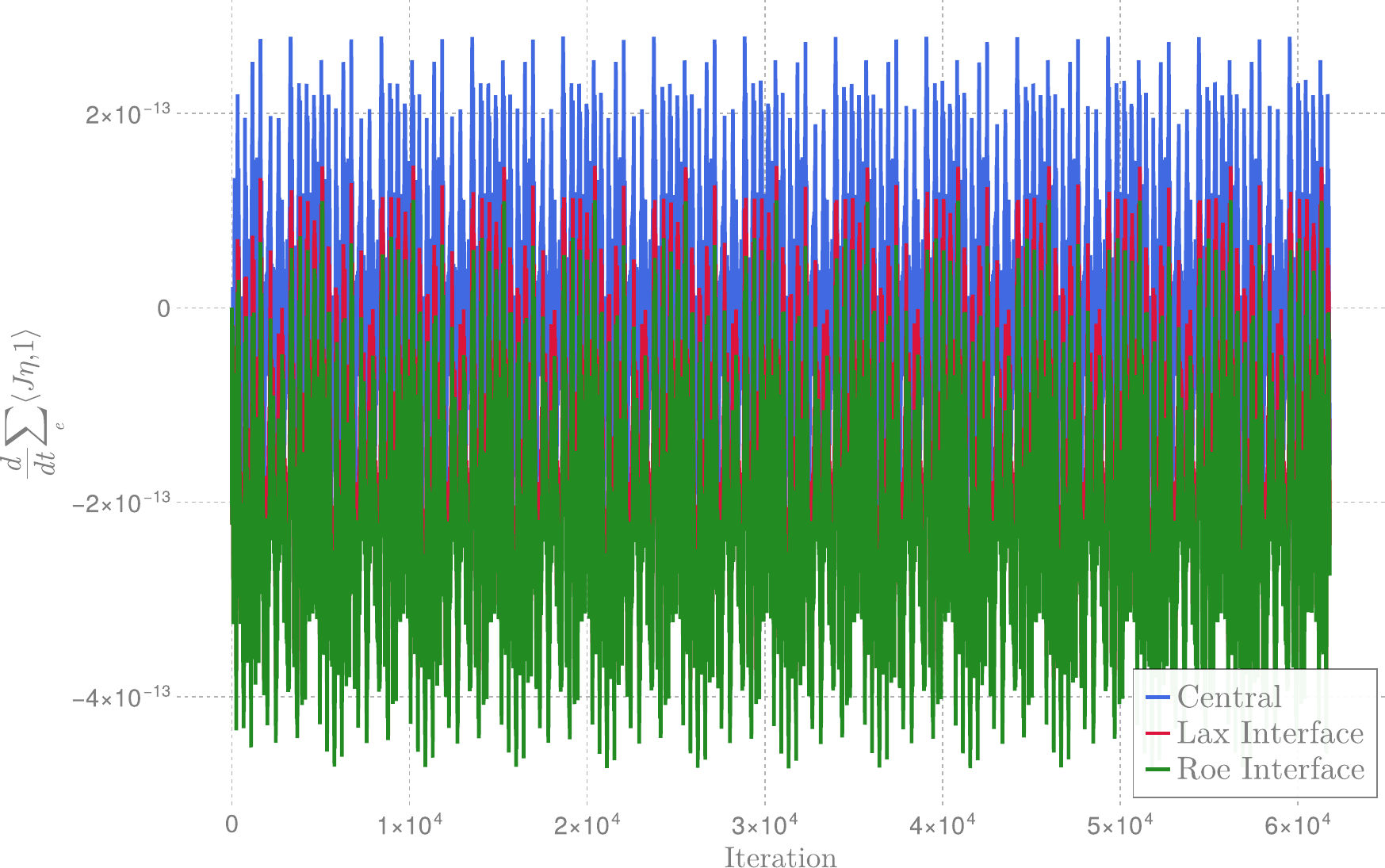}
        \caption{$48\times48$ elements, $P=6$.}
        \label{fig:IVh48P6}
    \end{subfigure}
    \caption{Discrete entropy balance versus iteration count for the isentropic vortex in a rotating frame for a coarse and a fine resolution.}
    \label{fig:IVentropy}
\end{figure}

The discrete entropy balance is also monitored throughout the simulation to confirm that entropy stability is maintained in the presence of rotation and to further confirm the entropy neutrality of the Coriolis source term. Figure~\ref{fig:IVentropy} reports this balance for a coarse ($24\times24$ elements, $P=3$) and a finer ($48\times48$ elements, $P=6$) resolution. The coarse case, Figure~\ref{fig:IVh24P3}, reports an entropy balance that is zero to machine precision for the purely entropy-conserving scheme, and a non-positive balance for the scheme with Roe interface dissipation, in agreement with Theorem~\ref{thm:semidiscrete-entropy}. The finer, well-resolved case, Figure~\ref{fig:IVh48P6}, shows an entropy balance that is zero to machine precision for all schemes, as expected for a smooth solution in which the interface jumps, and hence the interface dissipation, are negligible. Since the discrete entropy balance~\eqref{eq:discrete-entropy-balance-monitor} contains the Coriolis source contribution~\eqref{eq:discrete-coriolis-neutral} in full, these results confirm that the discrete Coriolis source produces no entropy.

\subsection{Validation and application: Rotating twisted blade in an annular duct}
\label{subsec:turbine}

Having established robustness and accuracy, we now validate the implementation on a configuration more representative of rotating machinery. A second aim is to demonstrate that the implementation in HORSES3D-GPU handles large-scale computations, since the present case involves approximately $5.4\times10^{6}$ solution nodes per variable at $P=3$ and is run on $1120$ CPU cores of a distributed-memory cluster. The present case considers a three-dimensional twisted blade in a laminar viscous flow with a rotating no-slip blade, free-slip duct walls, rotationally periodic boundaries, and inflow and outflow conditions. Blade forces are then compared against a solution obtained from the commercial finite-volume solver ANSYS Fluent. 

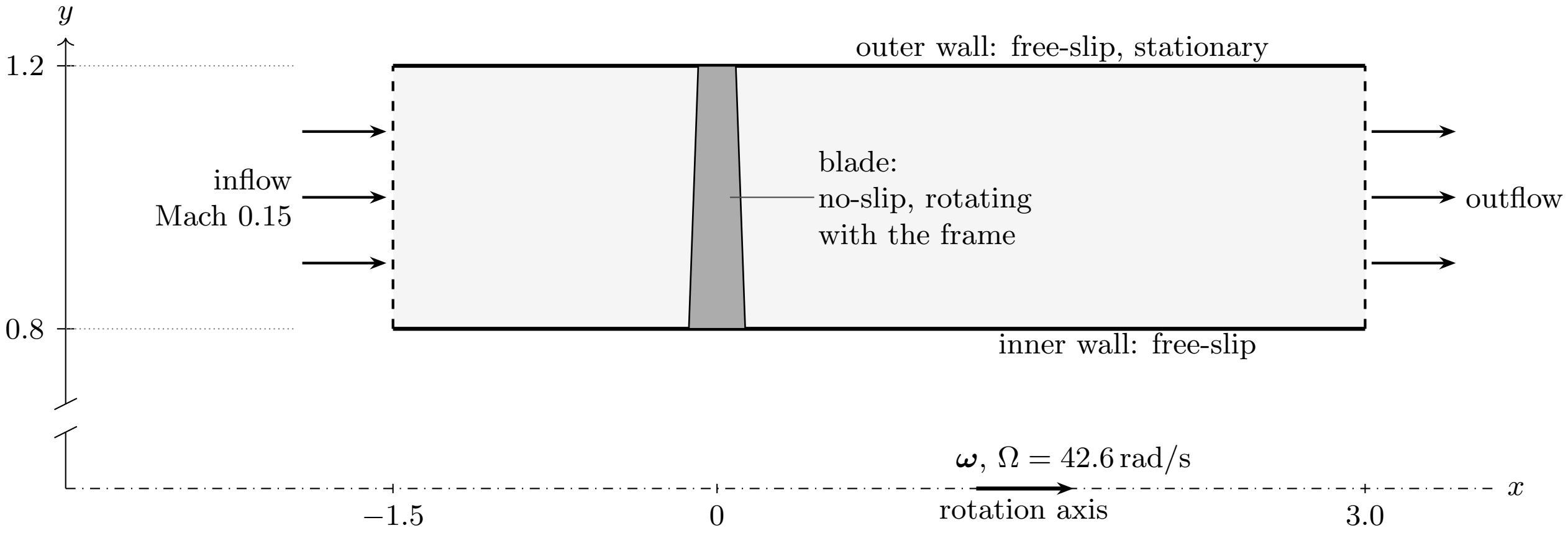
\begin{figure}[htbp]
\centering
\begin{tikzpicture}[font=\footnotesize,
  wall/.style = {very thick},
  open/.style = {thick, dashed},
  vel/.style  = {-{Stealth[length=5pt]}, thick},
  lbl/.style  = {font=\footnotesize, inner sep=1pt}]
  \fill[gray!8] (-3.450,1.700) rectangle (6.900,4.500);
  \draw[wall] (-3.450,4.500) -- (6.900,4.500);
  \draw[wall] (-3.450,1.700) -- (6.900,1.700);
  \draw[open] (-3.450,1.700) -- (-3.450,4.500);
  \draw[open] (6.900,1.700) -- (6.900,4.500);
  \fill[gray!65, draw=black, line width=0.5pt] (-0.300,1.700) -- (0.300,1.700) -- (0.200,4.500) -- (-0.200,4.500) -- cycle;
  \draw[dash dot] (-6.935,0.000) -- (8.280,0.000) node[right] {$x$};
  \draw[vel, very thick] (2.760,0.000) -- (3.795,0.000) node[above] {$\boldsymbol{\omega}$, $\Omega=42.6$\,rad/s};
  \node[lbl, below=2pt] at (3.266,0.000) {rotation axis};
  \draw (-6.935,0.000) -- (-6.935,0.600);
  \draw[->] (-6.935,0.900) -- (-6.935,4.800) node[above] {$y$};
  \draw (-7.055,0.540) -- (-6.815,0.660);
  \draw (-7.055,0.840) -- (-6.815,0.960);
  \draw (-3.450,0.050) -- (-3.450,-0.050) node[below] {$-1.5$};
  \draw (0.000,0.050) -- (0.000,-0.050) node[below] {$0$};
  \draw (6.900,0.050) -- (6.900,-0.050) node[below] {$3.0$};
  \draw (-6.843,1.700) -- (-7.027,1.700) node[left] {$0.8$};
  \draw[gray, densely dotted] (-6.935,1.700) -- (-4.485,1.700);
  \draw (-6.843,4.500) -- (-7.027,4.500) node[left] {$1.2$};
  \draw[gray, densely dotted] (-6.935,4.500) -- (-4.485,4.500);
  \draw[vel] (-4.416,2.400) -- (-3.519,2.400);
  \draw[vel] (6.969,2.400) -- (7.866,2.400);
  \draw[vel] (-4.416,3.100) -- (-3.519,3.100);
  \draw[vel] (6.969,3.100) -- (7.866,3.100);
  \draw[vel] (-4.416,3.800) -- (-3.519,3.800);
  \draw[vel] (6.969,3.800) -- (7.866,3.800);
  \node[lbl, anchor=east, align=right] at (-4.480,3.100) {inflow\\Mach $0.15$};
  \node[lbl, anchor=west] at (7.930,3.100) {outflow};
  \node[lbl, above] at (3.680,4.500) {outer wall: free-slip, stationary};
  \node[lbl, below] at (4.370,1.700) {inner wall: free-slip};
  \draw[thin, gray!60!black] (0.138,3.100) -- (1.035,3.100) node[anchor=west, lbl, text=black, align=left] {blade:\\no-slip, rotating\\with the frame};
\end{tikzpicture}
\caption{Schematic $x$-$y$ section of the computational domain through the blade (not to scale). The blade cut narrows towards the outer wall as $\theta$ increases, see~\eqref{eq:blade-twist}. The periodic faces of the $60^\circ$ sector lie in front of and behind the plane of the figure.}
\label{fig:rotor-geometry}
\end{figure}

\begin{figure}[htbp]
\centering
\begin{subfigure}[t]{0.49\linewidth}
\centering
\includegraphics[width=\linewidth]{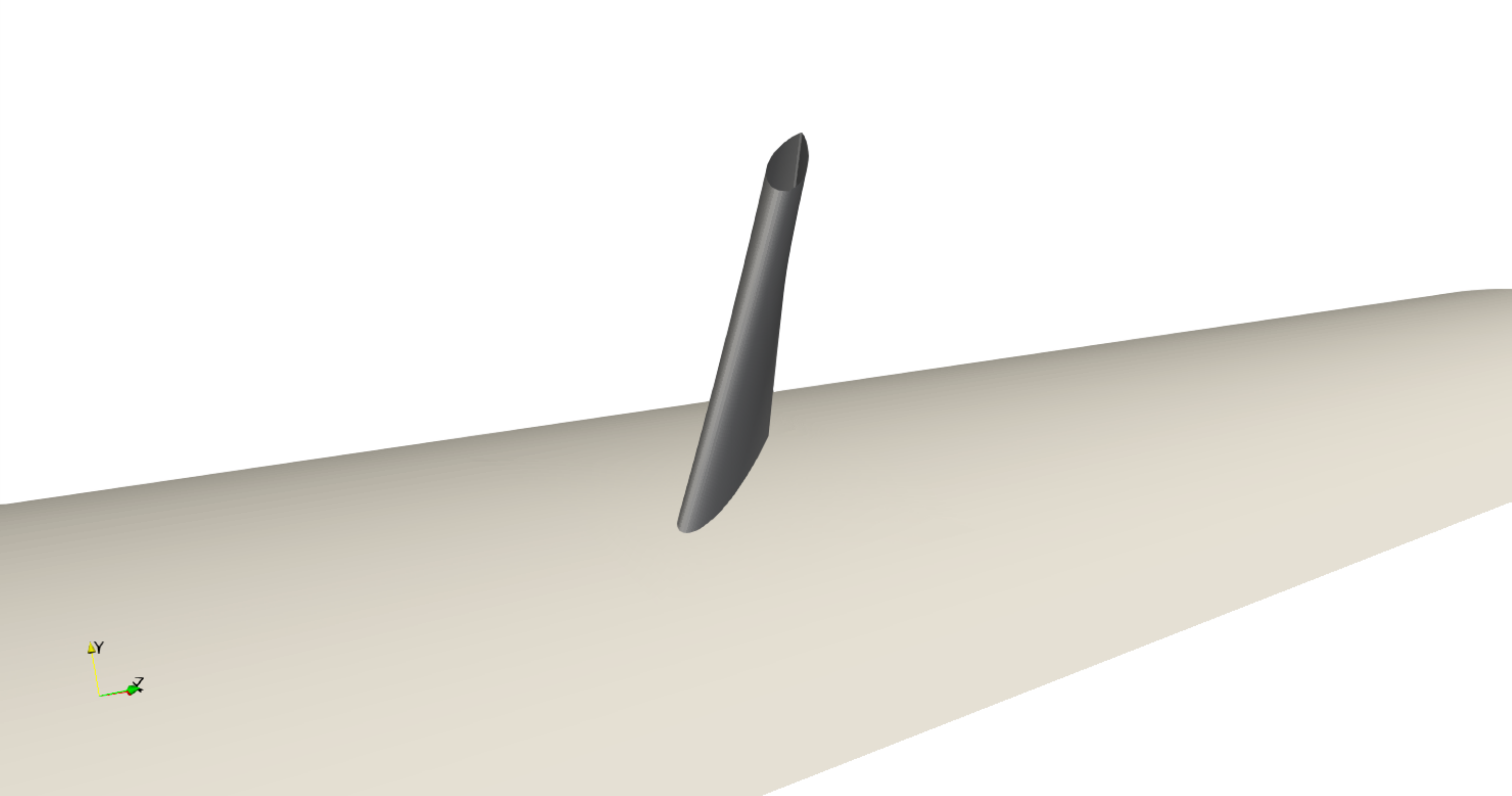}
\caption{Twisted blade on the inner wall.}
\label{fig:rotor-blade}
\end{subfigure}
\hfill
\begin{subfigure}[t]{0.49\linewidth}
\centering
\includegraphics[width=\linewidth]{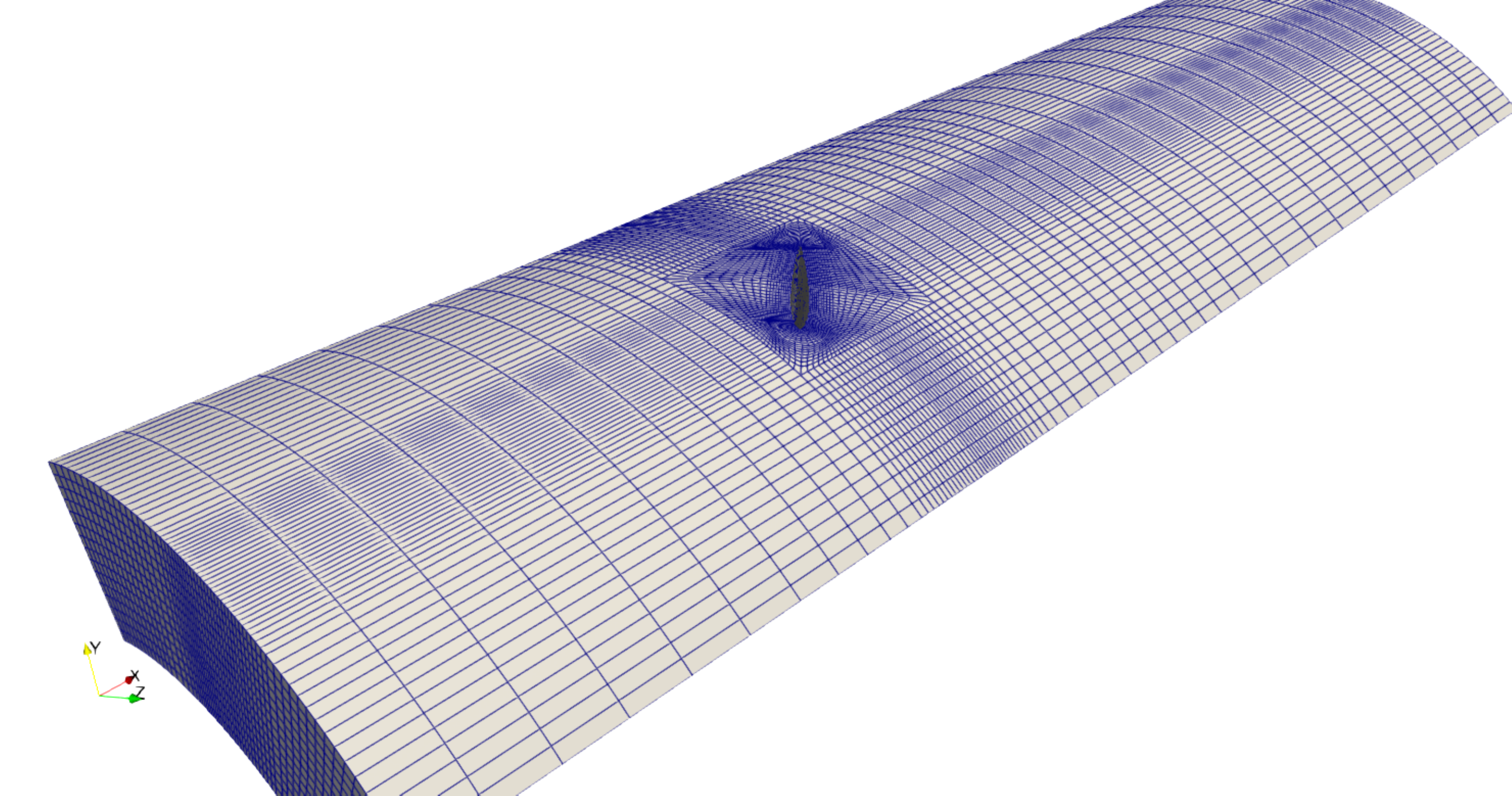}
\caption{Surface mesh on the inner wall and on an end face of the sector, refined around the blade.}
\label{fig:rotor-mesh}
\end{subfigure}
\caption{Three-dimensional view of the rotating twisted blade case.}
\label{fig:rotor-3d}
\end{figure}

\paragraph{Case setup.} The configuration, shown as an $x$-$y$ section in Figure~\ref{fig:rotor-geometry}, is a twisted blade rotating about the $x$-axis inside an annular duct. The duct is bounded by an inner wall at $R_{\mathrm{hub}}=0.8$ and an outer wall at $R_{\mathrm{out}}=1.2$, and extends axially from $x=-1.5$ to $x=3.0$. The blade spans the full height of the annulus with no tip clearance. The blade section is a NACA~0012 profile of constant chord $c=0.35$. The blade is twisted so that it meets the incoming flow at the same angle of attack $\alpha$ along its whole span. The blade angle to the $x$-axis, which sets the twist, is
\begin{equation}
\theta(r)=\arctan\!\left(\frac{\Omega r}{U_\infty}\right)-\alpha,
\qquad \alpha=2^\circ.
\label{eq:blade-twist}
\end{equation}
The inflow Mach number is set to $0.15$, which implies an inflow velocity $U_\infty=51.1$~m/s, and we choose a tip speed ratio $\lambda=\Omega R_{\mathrm{out}}/U_\infty=1$, which implies a rotation rate $\Omega=42.6$~rad/s about the $x$-axis through the origin. The blade angle $\theta$ then ranges from $31.7^\circ$ at the inner wall to $43.0^\circ$ at the outer wall, giving the twisted blade shown in Figure~\ref{fig:rotor-blade}. The computational domain is a $60^\circ$ sector of the duct containing the blade, bounded by a pair of rotationally periodic faces.

We choose a chord Reynolds number $\mathrm{Re}_c=\rho|\boldsymbol{u}_r|c/\mu=300$, based on the relative velocity at mid-span, $|\boldsymbol{u}_r|=\sqrt{U_\infty^2+(\Omega r)^2}=66.5$~m/s at $r=1$, which for a density $\rho=1.221~\mathrm{kg/m^3}$ implies a reference viscosity $\mu=0.0948~\mathrm{Pa\,s}$. At such a low Reynolds number, the flow is expected to be steady in the rotating frame. The blade surface is a no-slip wall rotating with the frame while the inner and outer walls of the duct are free-slip. The inflow prescribes the axial velocity, and the two remaining faces of the sector are coupled by rotational periodicity. The mesh, shown in Figure~\ref{fig:rotor-mesh}, is a structured mesh of $84\,480$ straight-sided hexahedral elements, refined around the blade.

The split-form DGSEM is used with a Roe interface flux. The solution is advanced in time with the third-order Runge--Kutta scheme until the blade forces no longer change to four significant digits, at which point the solver residuals have levelled off at about $10^{-4}$. It is first computed at $P=2$, that is $84\,480\times3^3\approx2.3\times10^{6}$ solution nodes per variable, and then restarted at $P=3$, $84\,480\times4^3\approx5.4\times10^{6}$ nodes, to verify that the blade forces are converged with respect to the resolution. The computation runs on $1120$ CPU cores ($10$ nodes) of MareNostrum~5. The reference solution is computed with the pressure-based solver of ANSYS Fluent 2024 R1~\cite{fluent2024}, using its own rotating-frame formulation and the same geometry, flow conditions and boundary conditions. Since the inflow Mach number is low, the flow is treated in Fluent as incompressible, with constant density. The Fluent mesh is obtained by refining the HORSES3D-GPU mesh uniformly twice, which gives $64\times84\,480=5\,406\,720$ cells, the same number of degrees of freedom per variable as the HORSES3D-GPU solution at $P=3$. Momentum is discretized with a second-order upwind scheme and pressure with a second-order scheme, and the steady equations are solved directly in the absolute velocity formulation. Since HORSES3D-GPU instead reaches the steady state by explicit time integration, the computational costs of the two solvers are not comparable and are not reported.

\begin{figure}[htbp]
\centering
\begin{subfigure}[t]{0.49\linewidth}
\centering
\includegraphics[width=\linewidth]{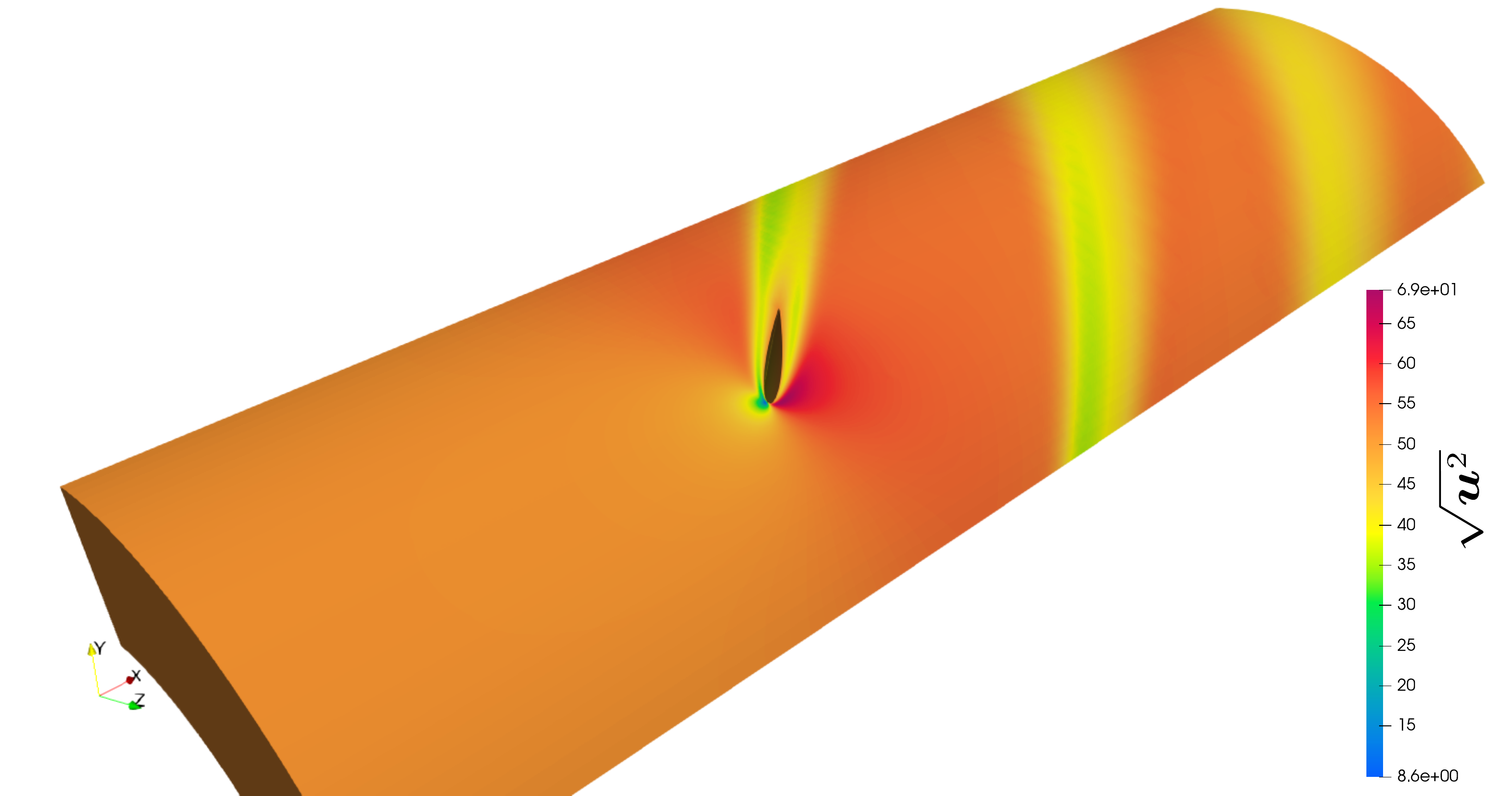}
\caption{HORSES3D-GPU, $P=2$.}
\label{fig:rotor-field-horses}
\end{subfigure}
\hfill
\begin{subfigure}[t]{0.49\linewidth}
\centering
\includegraphics[width=\linewidth]{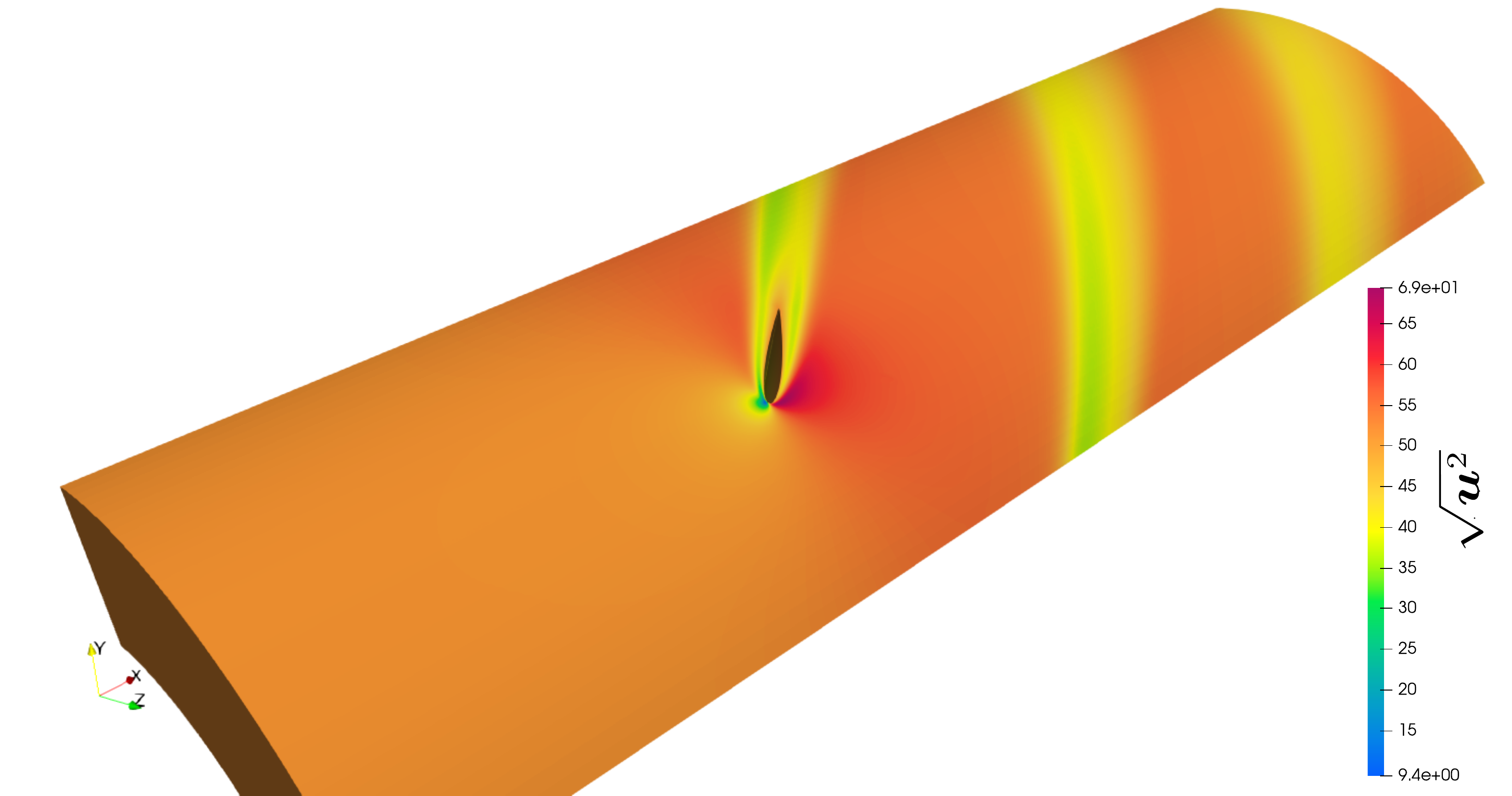}
\caption{Fluent.}
\label{fig:rotor-field-fluent}
\end{subfigure}
\caption{Velocity magnitude (m/s) on the inner wall of the rotating twisted blade case.}
\label{fig:rotor-field}
\end{figure}

\paragraph{Results.} Table~\ref{tab:rotor-forces} compares the integrated blade forces. Between $P=2$ and $P=3$ the total force changes by at most $0.6\%$ in any component, so that the HORSES3D-GPU forces are converged with respect to the resolution. The total force computed with HORSES3D-GPU at $P=2$ differs from the Fluent reference by at most $5.3\%$ in any component, and at $P=3$ by at most $4.7\%$. The agreement of the total force is dominated by the viscous contribution, which at this Reynolds number is about three times larger than the pressure contribution and agrees to within $1\%$. The pressure contribution differs more, by up to $19\%$ in individual components, which we attribute to the different models, compressible in HORSES3D-GPU and incompressible in Fluent, and their discretizations.

\begin{table}[htbp]
\centering
\begin{tabular}{llrrrr}
\toprule
Solver and mesh & Contribution & $F_x$ (N) & $F_y$ (N) & $F_z$ (N) & $|\boldsymbol{F}|$ (N) \\
\midrule
HORSES3D-GPU, $P=2$ & pressure & 11.72 & 9.911 & $-16.16$ & 22.29 \\
$84\,480$ elements & viscous  & 54.03 & 26.28 & $-34.07$ & 69.07 \\
$2.3\times10^{6}$ DOF & total    & 65.75 & 36.19 & $-50.22$ & 90.31 \\
\midrule
HORSES3D-GPU, $P=3$ & pressure & 11.56 & 9.817 & $-16.00$ & 22.05 \\
$84\,480$ elements & viscous  & 53.86 & 26.20 & $-33.93$ & 68.84 \\
$5.4\times10^{6}$ DOF & total    & 65.42 & 36.01 & $-49.93$ & 89.83 \\
\midrule
Fluent          & pressure & 12.82 & 8.259 & $-13.60$ & 20.43 \\
$5.4\times10^{6}$ cells & viscous  & 54.40 & 26.34 & $-34.12$ & 69.41 \\
                & total    & 67.22 & 34.60 & $-47.71$ & 89.40 \\
\bottomrule
\end{tabular}
\caption{Integrated force on one blade in newtons, decomposed into pressure and viscous contributions, with the number of elements and of degrees of freedom (DOF) per variable of each solution.}
\label{tab:rotor-forces}
\end{table}

Figure~\ref{fig:rotor-field} compares the velocity magnitude on the inner wall computed with HORSES3D-GPU at $P=2$ and with Fluent, and the two fields are visually indistinguishable.

The blade forces computed with the split-form scheme agree with the Fluent reference to within $4.7\%$ at $P=3$ in each component of the total force, which validates the implementation of the rotating-frame formulation, including its viscous terms, wall and rotationally periodic boundary conditions, and parallel execution. Together with the two preceding cases, this shows that the rotating-frame scheme can be applied to a three-dimensional, viscous rotating-blade configuration of practical type.

\section{Conclusion}
\label{sec:conclusion}
We have presented a continuous and semi-discrete entropy-stability analysis of a split-form high-order DGSEM for the compressible Navier--Stokes equations in a single rotating reference frame, written in the absolute formulation. At the continuous level, the Coriolis source term was shown to be entropy neutral, performing no work and making no contribution to the entropy balance. At the discrete level, we derived an entropy-conserving two-point flux of Chandrashekar type for the rotating frame, and showed that the residual this flux leaves between nodes of the same element, caused by the jump in the frame velocity, makes no net contribution to the entropy balance on straight-sided elements with polynomial degree $P\geq3$. The analysis does not extend to curved elements, whereas the interface flux and the entropy neutrality of the Coriolis source hold on any conforming mesh. The argument for the residual does not rely on the particular form of the rotating-frame flux, and may therefore be useful for other formulations. Combined with the split-form volume discretization, the BR1 viscous treatment, and the summation-by-parts property of the Gauss--Lobatto DGSEM, these results give a scheme that satisfies a semi-discrete entropy inequality. Numerical experiments confirmed the spectral convergence of the scheme on an isentropic vortex carried by the rotation of the frame, its robustness on an under-resolved rotating Taylor--Green vortex, for which the standard DGSEM diverges, and the validity of the implementation on a viscous flow past a rotating twisted blade, computed with $5.4$ million degrees of freedom per variable on $1120$ CPU cores, whose total blade force agrees with ANSYS Fluent to within $4.7\%$ in each component.

\section*{Acknowledgments}
{A.B., G.R. and E.F. acknowledge the funding received by the Grant DeepCFD (Project No. PID2022-137899OB-I00) funded by MICIU/AEI/10.13039/501100011033 and by ERDF, EU. 

L.Z. and E.F. acknowledge the support of the Marie Skłodowska-Curie Postdoctoral Fellowship (No.~101149790).

This research has received funding from the European Union (ERC, Off-coustics, project number 101086075). However, the views and opinions expressed are those of the authors alone and do not necessarily reflect those of the European Union or the European Research Council. Neither the European Union nor the granting authority can be held responsible for them.

The authors thankfully acknowledge the RES resources provided by the Barcelona Supercomputing Centre (BSC) in MareNostrum~5 to activity  IM-2026-1-0006 and IM-2026-2-0010. 

}

\begin{appendices}

\section{Derivation of Entropy-Conserving Flux}
\label{app:flux-derivation}
\subsection{The entropy-conserving flux}
We derive the entropy-conserving numerical flux~\eqref{eq:entropy-flux-SRF} for the rotating-frame formulation, following the structure of the derivation in \textcite{chandrashekar2013}. The flux must satisfy the entropy conservation condition:
\begin{equation}
\jump{\boldsymbol{w}}^{\top} \boldsymbol{F}^{\mathrm{SRF},*} - \jump{\boldsymbol{\psi}^{\mathrm{SRF}}} = 0.
\label{eq:entropy-condition-app}
\end{equation}
We recast the derivation in terms of the parameter vector $\boldsymbol{z} = (\rho, \boldsymbol{u}_r, \beta)^{\top}$, where $\beta = \rho/(2p)$. The entropy variables in terms of $\boldsymbol{z}$ are
\begin{equation}
\boldsymbol{w}_z =
\begin{pmatrix}
\dfrac{\gamma}{\gamma - 1} + \ln(z_1) + \dfrac{1}{\gamma-1}\ln(2 z_3) - |z_2+\boldsymbol{u}_\Omega|^2 z_3 \\[10pt]
2 (z_2+\boldsymbol{u}_\Omega) z_3 \\[10pt]
-2 z_3
\end{pmatrix},
\end{equation}
and the entropy potential is $\boldsymbol{\psi}^{\mathrm{SRF}} = z_1 z_2 = \rho \boldsymbol{u}_r$.
Expanding condition~\eqref{eq:entropy-condition-app} with $\jump{\text{const}}=0$ yields
\begin{equation}
\jump{\ln(z_1)} f^1 + \dfrac{1}{\gamma-1} \jump{\ln(2z_3)} f^1 - \jump{|z_2+\boldsymbol{u}_\Omega|^2 z_3}f^1 + 2 \jump{(z_2+\boldsymbol{u}_\Omega) z_3 } \cdot\boldsymbol{f}^2 -2 \jump{z_3}f^3 - \jump{z_1 z_{2,i}} = 0,
\end{equation}
for the flux in direction $i$, where $f^1$, $\boldsymbol{f}^2$ and $f^3$ are its mass, momentum and energy components to be determined.
Using the identities $\jump{\ln(a)} = \jump{a}/\aver{a}_{\ln}$, $\jump{a b} = \jump{a} \aver{b} + \aver{a} \jump{b}$, and $\jump{\boldsymbol{u}_\Omega} = 0$ (where the jump and average operators were defined in Section~\ref{subsec:numerical-fluxes}), we expand
\begin{align*}
    \dfrac{\jump{z_1}}{\aver{z_1}_{\ln}}f^1
    +\dfrac{1}{\gamma -1}  \dfrac{\jump{z_3}}{\aver{z_3}_{\ln}}f^1
    - \aver{|z_2+\boldsymbol{u}_\Omega|^2} \jump{z_3}f^1
    - 2 \aver{z_3} \aver{z_2+\boldsymbol{u}_\Omega}\cdot \jump{z_2} f^1 \\
    + 2 \aver{z_2+\boldsymbol{u}_\Omega}\cdot\boldsymbol{f}^2 \jump{z_3}
    + 2 \aver{z_3}\jump{z_2}\cdot \boldsymbol{f}^2
    -2 \jump{z_3}f^3
    - \aver{z_1} \jump{z_{2,i}}
    - \aver{z_{2,i}} \jump{z_1} = 0.
\end{align*}
Matching coefficients of $\jump{z_1}$ gives
\begin{equation}
    \dfrac{f^1}{\aver{z_1}_{\ln}} - \aver{z_{2,i}} = 0
    \implies
    f^1 = \aver{z_1}_{\ln} \aver{z_{2,i}} = \aver{\rho}_{\ln} \aver{u_{r,i}}.
\end{equation}
Matching coefficients of $\jump{z_2}$, component by component,
\begin{equation}
 - 2 \aver{z_3} \aver{z_2+\boldsymbol{u}_\Omega}  f^1
  + 2 \aver{z_3} \boldsymbol{f}^2
  - \aver{z_1}\boldsymbol{e}_i = 0 \implies
  \boldsymbol{f}^2 = \aver{z_1}_{\ln} \aver{z_{2,i}} \aver{z_2+\boldsymbol{u}_\Omega} + \dfrac{\aver{z_1}}{2 \aver{z_3}}\boldsymbol{e}_i.
\end{equation}
This gives the momentum flux:
\begin{equation}
\boldsymbol{f}^2 = \aver{\rho}_{\ln} \aver{u_{r,i}} \aver{\boldsymbol{u}} + p_{\mathrm{num}}\,\boldsymbol{e}_i, \quad \text{where the numerical pressure is } p_{\mathrm{num}} = \frac{\aver{\rho}}{2\aver{\beta}}.
\end{equation}
Matching coefficients of $\jump{z_3}$ gives
\begin{equation}
\dfrac{1}{\gamma -1}  \dfrac{f^1}{\aver{z_3}_{\ln}}
- \aver{|z_2+\boldsymbol{u}_\Omega|^2} f^1
+ 2 \aver{z_2+\boldsymbol{u}_\Omega}\cdot\boldsymbol{f}^2
-2 f^3 = 0.
\end{equation}
Substituting $f^1$ and $\boldsymbol{f}^2$,
\begin{equation}
2 f^3 = \aver{\rho}_{\ln} \aver{u_{r,i}}
  \left(
  \dfrac{1}{(\gamma-1) \aver{\beta}_{\ln}}
  - \aver{|\boldsymbol{u}|^2}
  + 2\left|\aver{\boldsymbol{u}}\right|^2
  \right)
  + 2\,p_{\mathrm{num}}\, \aver{u_i}.
\end{equation}
Splitting $\aver{u_i} = \aver{u_{r,i}} + \aver{u_{\Omega,i}}$ and absorbing the relative part into the mass-flux factor gives
\begin{equation}
f^3 = \aver{\rho}_{\ln} \aver{u_{r,i}}\, h_{\mathrm{num}} + p_{\mathrm{num}}\, \aver{u_{\Omega,i}},
\end{equation}
with the numerical enthalpy
\begin{equation}
h_{\mathrm{num}} \coloneqq
  \dfrac{1}{2(\gamma-1) \aver{\beta}_{\ln}}
  - \dfrac{1}{2} \aver{|\boldsymbol{u}|^2}
  + \dfrac{p_{\mathrm{num}}}{\aver{\rho}_{\ln}}
  + \left|\aver{\boldsymbol{u}}\right|^2 .
\label{eq:numerical-enthalpy}
\end{equation}
Combining these results yields the entropy-conserving flux~\eqref{eq:entropy-flux-SRF}.

\subsection{The frame-velocity residual}
\label{app:frame-residual}
If $\jump{\boldsymbol{u}_\Omega}\neq0$, as between two nodes of an element, the expansion above changes in exactly two places, both through $\jump{\boldsymbol{u}}=\jump{z_2}+\jump{\boldsymbol{u}_\Omega}$. In the first entropy variable, $\jump{|\boldsymbol{u}|^2}=2\aver{\boldsymbol{u}}\cdot\jump{\boldsymbol{u}}$ gives the additional term $-2\aver{\beta}\bigl(\aver{\boldsymbol{u}}\cdot\jump{\boldsymbol{u}_\Omega}\bigr)f^1$. In the momentum entropy variable $2(z_2+\boldsymbol{u}_\Omega)z_3$, it gives the additional term $2\aver{\beta}\jump{\boldsymbol{u}_\Omega}\cdot\boldsymbol{f}^2$. Neither term is proportional to a jump in $\boldsymbol{z}$, so the coefficient matching for $f^1$, $\boldsymbol{f}^2$ and $f^3$ is unaffected and the flux is unchanged. The two terms remain in the entropy condition as the residual
\begin{equation}
r_i = 2\aver{\beta}\Bigl(\jump{\boldsymbol{u}_\Omega}\cdot\boldsymbol{f}^2 - f^1\,\aver{\boldsymbol{u}}\cdot\jump{\boldsymbol{u}_\Omega}\Bigr).
\end{equation}
Substituting $\boldsymbol{f}^2=f^1\aver{\boldsymbol{u}}+p_{\mathrm{num}}\boldsymbol{e}_i$, the terms in $f^1$ cancel, and with $p_{\mathrm{num}}=\aver{\rho}/(2\aver{\beta})$,
\begin{equation}
r_i = 2\aver{\beta}\,p_{\mathrm{num}}\jump{u_{\Omega,i}} = \aver{\rho}\jump{u_{\Omega,i}},
\end{equation}
which is~\eqref{eq:residual-value}.

\end{appendices}

\printbibliography

\end{document}